\documentclass{amsart}

\newtheorem{tm}{Theorem}[section]

\newtheorem{prop}{Proposition}[section]
\newtheorem{lm}{Lemma}[section]

\theoremstyle{remark}
\newtheorem{rk}{Remark}[section]

\numberwithin{equation}{section} 
\usepackage{graphicx} 
\usepackage{extarrows}
\usepackage{latexsym}
\usepackage{amsmath}
\usepackage{amssymb}
\usepackage{amsfonts}
\usepackage{verbatim}
\usepackage{mathrsfs}
\usepackage[modulo]{lineno}
\usepackage{color}
\usepackage{xcolor}
\usepackage{soul}
\allowdisplaybreaks[4]

\usepackage[T1]{fontenc}
\usepackage[utf8]{inputenc} 
\usepackage{booktabs}
\usepackage{float}
\usepackage[colorlinks=true, linkcolor=blue, citecolor=blue, urlcolor=blue]{hyperref}

\begin{document}
	
	\title[Weak Error of Superlinear SPDEs with Multiplicative Noise]
	{Weak Error Estimates for Spectral Galerkin Approximation of Superlinear SPDEs with Multiplicative Noise}
	\author{Minxing Zhang, Yongkui Zou}
	\address{School of Mathematics, Jilin University, Changchun 130012, China}
	\email{zhangminxingjlu@163.com, zouyk@jlu.edu.cn}
	
	\author{Zhihui Liu}
	\address{Department of Mathematics \& National Center for Applied Mathematics Shenzhen (NCAMS) \& Shenzhen International Center for Mathematics, Southern University of Science and Technology, Shenzhen 518055, China}
	\email{liuzh3@sustech.edu.cn}
	
	\author{Yanzhao Cao}
	\address{Department of Mathematics and Statistics, Auburn University, Auburn, AL 36840, USA}
	\email{yzc0009@auburn.edu}
	
	\begin{abstract}
		We establish sharp weak error estimates for the spectral Galerkin approximation of a class of superlinear stochastic partial differential equations with multiplicative noise. The main difficulty is that existing estimates for the variational solution processes yield only low regularity for the derivatives of the solution to the associated backward Kolmogorov equation. This is insufficient to obtain sharp weak error estimates for the numerical approximations when the solution's Sobolev regularity index exceeds \(1\). To obtain refined regularity estimates, we introduce an auxiliary process based on the drift-implicit Euler scheme, derive its Sobolev and Malliavin estimates, and establish uniform estimates for the derivatives of the corresponding discrete functional, which can be viewed as a discrete analog of the  solution. Using the strong convergence of the auxiliary process, we transfer these discrete estimates to the corresponding estimates for . Consequently, for spacial dimension \(d=1,2,3\) and \(\gamma\in[1,2)\) satisfying \(\gamma>d/2\), we establish weak convergence of order \(2\gamma\), which is twice the known sharp strong convergence order \(\gamma\) for the stochastic Galerkin approximation. Finally,  we verify this result through numerical experiments.
	\end{abstract}
	\keywords {superlinear SPDEs, multiplicative noise, backward Kolmogorov equation, weak error estimate, spectral Galerkin approximation}
	\subjclass[2020]{65C30, 60H15, 60H35}
	
	\maketitle

	\section{Introduction}\label{sec-introduction}
	
	Stochastic reaction--diffusion equations with polynomial drift provide mathematical models for phenomena in which diffusion, nonlinear reaction, and random fluctuations interact. For example, the stochastic Allen--Cahn equation (SACE) is a  phase-field model for diffuse interfaces and noise-induced phase transitions, while the stochastic Nagumo and Ginzburg--Landau equations describe  the relaxation of nonconserved order parameters and pattern-forming dynamics \cite{GarciaOjalvoParrondoSanchoVandenBroeck1996, HohenbergHalperin1977}. In applications, one is often interested not only in individual realizations but also in statistical quantities of interest (QoIs), such as expectations of observables and long-time averages. Since exact solutions to these stochastic partial differential equations (SPDEs) are generally inaccessible, accurate numerical simulation is essential for computing these QoIs and understanding the underlying dynamics. For QoIs, weak errors are often more informative than strong errors because they measure the error in the induced probability law through test functions \cite{WangCao2026, ZhangZouCao2026}.
	
	In this paper, we study the spatial weak convergence of stochastic Galerkin approximations (SGA)  to a class of superlinear SPDE with multiplicative noise. Let $\gamma>0$ denote the spatial Sobolev regularity index of the exact solution. The strong spatial convergence order is typically $\gamma$, whereas the expected {\it sharp} weak convergence order doubles the strong convergence order, i.e., $2\gamma$. Our goal is to establish  this  sharp convergence  order in the difficult regime $\gamma\ge1$, where the drift is superlinear, and the noise is multiplicative in the SPDE class under consideration.
	
	The central difficulty is the regularity of the backward Kolmogorov equation (BKE) associate with the SPDEs \cite{BrehierDebussche2018,DaPratoZabczyk2014}, which describes how the expected value of an observable of the solution changes as the system evolves from different initial states and links the dynamics of the SPDE with the statistical quantities of interest. Weak-error representations involve the first and second Fr\'echet derivatives of its solution, and these derivatives must be sufficiently regular in space to produce the factor $2\gamma$. However, the variational equations for multiplicative-noise SPDEs contain stochastic integrals involving derivatives of the diffusion coefficient. A direct estimate with Burkholder--Davis--Gundy (BDG) inequality requires square-integrable semigroup kernels and yields only fractional regularity below one-half order. That regularity is insufficient when $\gamma\ge1$; consequently, the standard variational approach cannot reach the sharp weak rate \cite{AnderssonLarsson2016, Debussche2011}.
	
	In this work, rather than estimating the derivatives of the BKE solution directly, we first study the discrete Kolmogorov functional generated by the drift-implicit Euler time discretization of the SGA. Specifically, we analyze the expected value of a test function along the auxiliary process at the temporal grid points. The implicit treatment of the nonlinear drift provides stability for this time-discrete process. At the same time, Malliavin duality allows the stochastic terms arising in the derivative estimates to be rewritten as time integrals. This reduces the temporal singularity that obstructs direct estimates for the continuous variational equations and yields the required Sobolev and Malliavin bounds for the discrete Kolmogorov functional. We then transfer the resulting estimates to the BKE using the strong convergence of the time-discrete approximation.
	
	Existing results for spatial Galerkin approximations establish the  relationship between strong and weak convergence rates. For  parabolic SPDEs, classical analyses establish the strong spatial convergence order $\gamma$ \cite{LiuQiao2021, QiWang2019, Thomee2006}. In settings with globally Lipschitz coefficients, as well as for superlinear SPDEs driven by additive noise, the corresponding weak analyses attain the weak convergence order $2\gamma$, up to an arbitrarily small loss \cite{AnderssonLarsson2016, CuiHongSun2021, ZhangZouCao2027}. These results show that, when the BKE possesses sufficient regularity, weak errors may converge at twice the strong rate.
	
	The situation is more delicate for multiplicative noise. For 1D SACE, Zhang et al.\ \cite{ZhangZouCao2026} obtained the order $2\gamma$ when $1/2<\gamma<1$. The present paper concerns a different regularity regime: superlinear SPDEs with multiplicative noise and $\gamma\in[1,2)$. In this regime, Zhang et al.\ \cite{ZhangZouZhangCao2026} studied a spectral Galerkin--drift-implicit Euler approximation for SACE. Cai et al.\ \cite{CaiLiuWu2026} established uniform-in-time weak and ergodic estimates for Galerkin tamed Euler approximations of a class of superlinear SPDEs with multiplicative noise. Their spatial weak estimates provide at most one additional order beyond the strong rate $\gamma$, whereas the optimal benchmark is $2\gamma$.
	
	Therefore, a spatial weak convergence result of order $2\gamma$ for the SGA of general superlinear SPDEs with multiplicative noise has not been established in the regime considered here. This paper addresses this gap by proving the required higher-order regularity of the BKE and deriving a refined weak rate, under the additional assumption that $A$ and $G$ share the same eigenbasis (see Theorem \ref{tm-err}). The main contribution of this paper can be summarized as follows. 
	
	\begin{enumerate}
		\item We establish high-order Sobolev and Malliavin estimates for the auxiliary drift-implicit Euler process associated with a class of superlinear SPDEs with multiplicative noise.
		\item We derive uniform high-order regularity estimates for the derivatives of the discrete Kolmogorov functional and transfer them to the BKE. This discrete-to-continuous regularity-transfer technique bypasses the low-regularity limitation of direct variational estimates for multiplicative-noise SPDEs.
		\item We prove the weak convergence order $2\gamma$ for the SGA when $d=1,2,3$ and $\gamma \in [1, 2)$ with $\gamma>d/2$. The rate is twice the known sharp strong convergence order $\gamma$ and closes the gap left by previous results for superlinear SPDEs with multiplicative noise.
	\end{enumerate}
	
	The rest of this paper is organized as follows. In Section~\ref{sec2}, we introduce the main assumptions and collect a priori estimates for the considered superlinear SPDEs. The auxiliary process is introduced in Section~\ref{sec3}, where we derive its Sobolev and Malliavin estimates. In Section~\ref{sec4}, we establish uniform estimates of the derivatives of the discrete functional and transfer these estimates to those for the BKE. In Section~\ref{sec5}, using the previous refined Kolmogorov regularity, we investigate sharp weak error estimates for the SGA. In the last section, we conduct numerical experiments to validate the weak convergence order for the stochastic Allen--Cahn, Nagumo, and Ginzburg--Landau equations.

	\section{Preliminaries}
	\label{sec2}
	
	\subsection{Notations}
	
	Let $\mathcal O\subset\mathbb R^d$, $d=1,2,3$, be a bounded convex domain with a polygonal or polyhedral boundary when $d=2$ or $3$, respectively. Let $H:=L^2(\mathcal O)$ be the Hilbert space equipped with the usual inner product $(\cdot,\cdot)$ and the induced norm $\|\cdot\|$, and let $V:=L^\infty(\mathcal O)$ be equipped with the essential supremum norm $\|\cdot\|_V$. For $s\ge0$ and $1<p<\infty$, let $H^{s,p}(\mathcal O)$ denote the Bessel potential space of order $s$ with integrability exponent $p$, and write $H^s(\mathcal O):=H^{s,2}(\mathcal O)$. For any integer \(m \ge 1\) and two Hilbert spaces $U_1$ and $U_2$, let \(\mathcal{C}_b^m(U_1; U_2)\) denote the space of mappings (not necessarily bounded) that have continuous and bounded Fréchet derivatives \(D^i\phi\) for \(1\le i\le m\).
	
	Denote by $A=-\Delta: \operatorname{Dom}(A) \subset H \to H$ the Dirichlet Laplacian on $H$. Then $A$ possesses a family of eigenpairs $\{(\lambda_j,\varphi_j)\}$ such that $\{\lambda_j\}$ is increasing with $\lambda_j \sim j^{2/d}$ as $j\to \infty$ and $\varphi_j$ forms an orthonormal basis of $H$. Moreover, one can define the fractional powers $A^\theta$ for $\theta \in \mathbb{R}$. For $\theta\ge 0$, let $\dot H^\theta$ be the domain of $A^{\theta/2}$ equipped with the norm $\|u\|_\theta := \|A^{\theta/2} u\|$ for $u \in \dot H^\theta$. For $\theta<0$, let $\dot H^\theta$ be the completion of $H$ with respect to the norm $\|u\|_\theta=\|A^{\theta/2}u\|$. Equivalently, $\dot H^\theta$ can be identified with the dual space of $\dot H^{-\theta}$ with $H$ as the pivot space.
	
	Set $U_0:= Q^{1/2}H$ and denote by $\mathcal{L}_2^\theta$ the space of Hilbert--Schmidt operators from $U_0$ to $\dot H^\theta$ for $\theta \in \mathbb{R}_+$ with norm $\|\cdot\|_{\mathcal{L}_2^\theta}$. Let $W := \{W(t) : t \ge 0\}$ be an $H$-valued $Q$-Wiener process on the stochastic basis $(\Omega,\mathcal F, \mathbb F:=\{\mathcal F_t\}_{t \ge 0}, \mathbb P)$, i.e., there exist eigenpairs $\{(q_j,\varphi_j)\}$ of $Q$, and a sequence of mutually independent 1D Brownian motions $\{\beta_j\}_{j=1}^\infty$ such that $W(t) = \sum_{j=1}^\infty \sqrt{q_j}\, \varphi_j \beta_j(t)$ for $t \ge 0$. We mainly focus on the trace-class case, i.e., $\sum_{j=1}^\infty q_j < \infty$.
	
	Throughout this paper, the terminal time $T$ is a fixed positive number; denote by $C$ a generic constant that depends on $T$ but is independent of the discretization parameters, which may take different values from one occurrence to another.  
	
	\subsection{Main assumptions}
	
	Consider the following SPDE with multiplicative noise: 
	\begin{align} \label{spde}
		dX(t)+ AX(t)dt = F(X(t))dt+G(X(t))dW(t),\quad t \in  [0,T];
		\quad X(0) = x,
	\end{align}
	where $F:\dot H^1\rightarrow\dot H^{-1}$ is a Nemytskii operator of $f:\mathbb R\rightarrow\mathbb R$, defined by
	\begin{equation*}
		F(u)(\xi):=f(u(\xi)),\quad u\in\dot H^1,\quad \xi\in\mathcal O,
	\end{equation*}
	and $G: H\rightarrow\mathcal L_2^0$ is a nonlinear diffusion operator.
	
	Throughout, we take the constants $q\ge 2$ when $d=1,2$ and $q=2$ when $d=3$, and $\gamma \in [1,2)$ with $\gamma>d/2$, so that the following Sobolev embeddings hold (see \cite{LiuQiao2021} for the reason of choice): 
	\begin{align} \label{emb}
		\dot H^1\hookrightarrow L^{2(q+1)}(\mathcal{O})\hookrightarrow H \hookrightarrow L^{\frac{2(q+1)}{2q+1}}(\mathcal{O})\hookrightarrow H^{-1}, \quad \dot H^\gamma\hookrightarrow V.
	\end{align}
	Our main assumptions on Eq.\ \eqref{spde} are as follows for certain constants $K_i>0$, $i=1,2,4,5$, and $K_3 \in \mathbb R$. 
	\begin{itemize}
		\item[(A1)] The function $f \in \mathcal C^3(\mathbb R)$ satisfies $f(0)=0$ and 
		\begin{align*}
			\xi f(\xi)\le K_1-K_2 |\xi|^{q+2}, \quad 
			f'(\xi)\le K_3, \quad 
			|f'''(\xi)|\le K_4 (1 + |\xi|^{q-2}), \quad \xi \in \mathbb R.
		\end{align*}
		
		\item[(A2)] The operator $G \in \mathcal{C}_b^{2}(H; \mathcal{L}_2^{0})$ satisfies $G(\dot{H}^{1})\subset \mathcal{L}_2^{1}$ and 
		\begin{align*}
			\|G(u)\|_{\mathcal{L}_2^{1}}\le K_5 (1+\|u\|_{1}),
			\quad u \in  \dot{H}^{1}.
		\end{align*}
		
		\item[(A3)] The initial value $x \in \dot H^\gamma$ is a deterministic element.
	\end{itemize}
	
	\begin{rk}
		The condition (A1) covers several classical stochastic reaction-diffusion equations arising in order-parameter relaxation and ferroelectric polarization dynamics, e.g., SACE \cite{HohenbergHalperin1977} with 
		$f(\xi)=\xi-\xi^3$, the stochastic Nagumo equation \cite{GarciaOjalvoSaguesSanchoSchimanskyGeier2002}
		with $f(\xi)=\xi (1-\xi) (\xi-\theta)$ for some constant $\theta$, and the real stochastic cubic--quintic Ginzburg--Landau equation \cite{vanSaarloosHohenberg1992} in one and two spatial dimensions with $f(\xi)=a\xi+c\xi^3-b\xi^5$ for some constants $a,c\ge0$ and $b>0$.
	\end{rk}

	From (A1), it is clear that there exists $C$ such that  
	\begin{align} \label{est-fu}
		\begin{split}
			\|F(u)\|\le C(1+\|u\|_1^{q+1}), \quad 
			& \|DF(z) w\| \le C (1 + \|z\|_V^q) \|w\|, \\
			(DF(v) w, w)\le K_3 \|w\|^2, \quad 
			& u\in\dot H^1,\quad v,z\in V,\quad w\in H.
		\end{split}
	\end{align}
	The following lemma establishes further properties of $F$.
	
	\begin{lm}
		Under (A1), there exists $C$ such that  
		\begin{align}\label{est-F-gamma} 
			\|F(z)\|_\gamma \le C(1+\|z\|_\gamma^{q+1}),
			\quad z \in \dot H^\gamma. 
		\end{align}
		Moreover, let $\varrho\in(1/4,1)$ and
		$\mu_1,\mu_2\in[0,\min\{1,d/2\})$ satisfy
		$\mu_1+\mu_2+2\varrho>d/2$. Then, for $u \in \dot H^1\cap V$ and
		$v_i\in\dot H^{\mu_i}$, $i=1,2$, there holds that 
		\begin{equation}\label{est-D^2F}
			\|D^2F(u)(v_1,v_2)\|_{-2\varrho}
			\le C(1+\|u\|_V^{q-1})
			\|v_1\|_{\mu_1}\|v_2\|_{\mu_2}.
		\end{equation}
	\end{lm}
	
	\begin{proof}  
Let $z\in\dot H^\gamma$. Since $f(0)=0$, we have $f(z)\in H_0^1(\mathcal O)$ with $\nabla f(z)=f'(z)\nabla z$.
		Then, for $\gamma=1$, \eqref{est-F-gamma} follows from the estimate \eqref{est-fu} and the embedding \eqref{emb}.
		
		To show \eqref{est-F-gamma} for $1<\gamma<2$, we use $\dot H^\gamma=H^\gamma(\mathcal O)\cap H_0^1(\mathcal O)$ with equivalent norms.
		By (A1), Gagliardo--Nirenberg inequality, and fractional chain rule, we have
		\begin{align*}
			&\|z\|_{H^{\gamma-1,\frac{2\gamma}{\gamma-1}}(\mathcal O)}\le C\|z\|_V^{\frac1\gamma}\|z\|_\gamma^{\frac{\gamma-1}{\gamma}},\quad
			\|\nabla z\|_{L^{2\gamma}(\mathcal O)}\le C\|z\|_V^{\frac{\gamma-1}{\gamma}}\|z\|_\gamma^{\frac1\gamma}, \\
			&\|f'(z)-f'(0)\|_{H^{\gamma-1,\frac{2\gamma}{\gamma-1}}(\mathcal O)}
			\le C(1+\|z\|_V^{q-1})\|z\|_{H^{\gamma-1,\frac{2\gamma}{\gamma-1}}(\mathcal O)}.  
		\end{align*}
		Since $\frac{\gamma-1}{2\gamma}+\frac{1}{2\gamma}=\frac12$, we apply the Kato--Ponce inequality \cite[Theorem~1]{GrafakosOh2014} after extension to $\mathbb R^d$. By \eqref{emb} and the above two estimates, we obtain
		\begin{align*}
			\|F(z)\|_\gamma
			&\le C\bigl(\|f(z)\|+\|f'(z)\nabla z\|_{H^{\gamma-1}(\mathcal O)}\bigr)\\
			&\le C(1+\|z\|_V^q)\|z\|_\gamma
			+C\|f'(z)-f'(0)\|_{H^{\gamma-1,\frac{2\gamma}{\gamma-1}}(\mathcal O)}\|\nabla z\|_{L^{2\gamma}(\mathcal O)}\\
			&\le C(1+\|z\|_V^q)\|z\|_\gamma
			+C(1+\|z\|_V^{q-1})\|z\|_V\|z\|_\gamma 
			\le C(1+\|z\|_\gamma^{q+1}).
		\end{align*}
		
		The proof of \eqref{est-D^2F} for $\varrho\in(1/4,1/2)$ can be found in \cite[Appendix~A]{CaiLiuWu2026}. The same argument applies to the case $\varrho\in[1/2,1)$. This completes the proof.
	\end{proof} 
	
	For any $N  \ge 1$, let $H_N = \mathrm{Span}\{\varphi_1,\ldots,\varphi_N\}$ be the spectral Galerkin approximate space. 
	Denote by $P_N: \dot H^{-1} \to H_N$ the usual discrete Dirichlet Laplacian and generalized orthogonal projection.
	Then the SGA to Eq.\ \eqref{spde} is defined by seeking an $\mathbb F$-adapted, $H_N$-valued Markov process $\{X^N(t): t\in[0,T]\}$ such that $X^N(0)=P_Nx$ and
	\begin{align}\label{Galerkin}
		dX^N(t)+AX^N(t)dt=P_NF(X^N(t))dt+P_NG(X^N(t))dW(t),\quad t\in(0,T].
	\end{align}
	
	Following similar arguments as those in \cite[Theorem~3.1 and Proposition~3.1]{LiuQiao2021}, one can establish the following a priori estimates for the SGA \eqref{Galerkin} (cf.\ \cite[Lemma~3.1]{CaiLiuWu2026}). For any $p\ge1$, there exists $C$ such that
	\begin{align}\label{est-XN}
		\sup_{t\in[0,T]}\mathbb E\|X^N(t)\|_\gamma^p
		\le C(1+\|x\|_\gamma^{p(q+1)}).
	\end{align}

	\section{Discrete Auxiliary Process and A priori Estimates}
	\label{sec3}
	
	In this section, we introduce a discrete auxiliary process associated with the SGA \eqref{Galerkin} and establish several a priori estimates. These estimates will be used in Section~\ref{sec4} to study the regularity of the BKE.
	For ease of notation, we suppress the dependence of the auxiliary process and the associated operators on $N$.  
	 
	Denote by $K_3^+=\max\{K_3,0\}$. Let $K$ be a positive integer satisfying $K\ge(4K_3^++2)T$, set $\tau=T/K$, and define $t_n=n\tau$ for $n=0,\ldots,K$. Throughout the analysis of the discrete auxiliary process, the time step-size therefore satisfies
	\begin{align}\label{aux-step-size}
		0 < \tau \le (4K_3^++2)^{-1}.
	\end{align}  
	
	Define a discrete adapted auxiliary process $\{X_n\}_{n=0}^K$ on $H_N$ with $X_0=P_Nx$ which is determined by the drift-implicit Euler discretization of Eq.\ \eqref{Galerkin}:
	\begin{align}\label{bem}
		X_{n+1}=X_n-\tau AX_{n+1}+\tau P_NF(X_{n+1})+P_NG(X_n)\Delta W_n, \quad n=0,\ldots,K-1,
	\end{align}
	where $\Delta W_n=W(t_{n+1})-W(t_n)$. By (A1) and \eqref{aux-step-size}, the mapping $v\mapsto v+\tau Av-\tau P_NF(v)$ is strongly monotone on $H_N$. Hence \eqref{bem} admits a unique adapted solution.
	Then we can define the following functional on the temporal grid points:
	\begin{align}\label{Utau}
	U^{\tau}(t_n, \cdot): = \mathbb{E}\phi(X_n), \quad n=0,\ldots,K.
	\end{align} 
	
	Define $S_\tau:=(I+\tau A)^{-1}$, then \eqref{bem} can be rewritten as
	\begin{align}\label{bem+}
		X_{n+1}=S_\tau X_n+\tau S_\tau P_NF(X_{n+1})+S_\tau P_NG(X_n)\Delta W_n.
	\end{align}
	Inductively on $n$ in \eqref{bem+} yields
	\begin{align}\label{bem-sum}
		X_{n+1}=S_\tau^{n+1}P_Nx+\tau\sum_{i=0}^{n}S_\tau^{n+1-i}P_NF(X_{i+1})+\sum_{i=0}^{n}S_\tau^{n+1-i}P_NG(X_i)\Delta W_i.
	\end{align}
	It is well-known that for any $\alpha \in [0,1]$ (cf. \cite[Lemma 5.2]{BrehierDebussche2018}),
	\begin{align}\label{est-stau}
		\|A^\alpha S_\tau^n\|_{\mathcal L(H)}\le Ct_n^{-\alpha}.
	\end{align}
	
	Consider the following variational equation of \eqref{bem+} along a solution $X_n$:
	\begin{align}\label{bem-var}
		u_{n+1}=S_\tau u_{n}+\tau S_\tau P_NDF(X_{n+1})u_{n+1}+S_\tau P_NDG(X_n)u_{n}\Delta W_n.
	\end{align}
	Define the one-step variational propagation operator $\Pi_n:H_N\to H_N$ associated with \eqref{bem-var} by
	\begin{align}\label{Pi-n}
		\Pi_nu=S_\tau u+\tau S_\tau P_NDF(X_{n+1})\Pi_nu+S_\tau P_NDG(X_n)u\Delta W_n.
	\end{align}
	For $0\le l\le n$, set $\Pi_{n:l}=\Pi_n\cdots\Pi_l$. We use the convention $\Pi_{n:n+1}=I$.

	\subsection{Sobolev estimates for auxiliary process}

	Let us begin with the following Sobolev regularity of the auxiliary process $\{X_n\}$.
	
	\begin{lm}\label{lm-est-Xn}  
		Assume (A1)--(A3). For any $p \ge 2$, there exists $C$ such that  
		\begin{align}  \label{est-Xn}
			\sup_{0\le n\le K} \|X_n\|_{L^p(\Omega;\dot H^\gamma)}\le C(1+\|x\|_\gamma^{q+1}).
		\end{align}
	\end{lm}
	
	\begin{proof} 	
		Let $0\le n\le K-1$. By \eqref{est-fu}, discrete BDG inequality, and the Sobolev embedding \eqref{emb}, we have
		\begin{align*}
			\|X_{n+1}\|_{L^p(\Omega;\dot H^\gamma)}
			& \le  \|A^{\gamma/2}S_\tau^{n+1}P_Nx\|+\tau\sum_{j=0}^n\|A^{\gamma/2}S_\tau^{n+1-j}P_NF(X_{j+1})\|_{L^p(\Omega;H)}\\
			& \quad +C \Big(\tau\sum_{j=0}^n\|A^{(\gamma-1)/2}S_\tau^{n+1-j}A^{1/2}P_NG(X_j)\|_{L^p(\Omega;\mathcal L_2^0)}^2 \Big)^{1/2}\\
			& \le  C\|x\|_\gamma+C\tau\sum_{j=0}^nt_{n-j+1}^{-\gamma/2}(1+\|X_{j+1}\|_{L^{p(q+1)}(\Omega;\dot H^1)}^{q+1})\\
			& \quad + C \Big(\tau\sum_{j=0}^nt_{n-j+1}^{1-\gamma}(1+\|X_j\|_{L^p(\Omega;\dot H^1)}^2) \Big)^{1/2}.
		\end{align*}
		It was shown in \cite[Proposition 2.1]{Liu2026} that 
		$\mathbb{E}\|X_n\|_1^p \le C(1+\|x\|_1^p)$.
		This, in combination with the above estimate, implies \eqref{est-Xn}. 
	\end{proof}	
	
	By the estimates \eqref{est-fu} and \eqref{est-Xn} and the Sobolev embedding \eqref{emb}, $X_{n+1} \in  V$ a.s., so that 
		$\|DF(X_{n+1})\|_{\mathcal L(H)}
		\le C(1+\|X_{n+1}\|_V^q)< \infty$ a.s. Define the bilinear form
		\begin{align*}
			a_n(v,w):=(v,w)+\tau(A^{1/2}v,A^{1/2}w)
			-\tau(P_NDF(X_{n+1})v,w),\quad v,w\in H_N.
		\end{align*}
		Since $P_N$ is the orthogonal projection onto $H_N$, we have
		\begin{align*}
			(P_NDF(X_{n+1})v,w)
			=(DF(X_{n+1})v,w)
			=(v,P_NDF(X_{n+1})w),\quad v,w\in H_N.
		\end{align*}
		Thus $a_n$ is symmetric and continuous on $H_N\times H_N$. Moreover, by \eqref{est-fu} and \eqref{aux-step-size},
		\begin{align}\label{an+}
			a_n(v,v)\ge(1-K_3^+\tau)\|v\|^2+\tau\|v\|_1^2
			\ge\frac34\|v\|^2+\tau\|v\|_1^2,\quad v\in H_N.
		\end{align}
		Since $H_N$ is finite-dimensional, the symmetry of $a_n$ and the coercivity estimate \eqref{an+} imply that $I+\tau A-\tau P_NDF(X_{n+1})$ is a self-adjoint and positive definite operator on $H_N$. Consequently, its inverse
		\begin{align}\label{Rn}
			R_n:=(I+\tau A-\tau P_NDF(X_{n+1}))^{-1}:H_N\to H_N
		\end{align}
		is well-defined, self-adjoint, and positive definite. Now applying $S_\tau^{-1}=I+\tau A$ to \eqref{Pi-n}, we get 
		\begin{align*}
			\Pi_nu=R_n(u+P_NDG(X_n)u\Delta W_n).
	\end{align*}
	
	We have the following stability properties of $R_n$ and $\Pi_{n:l}$.
	
	\begin{lm}
		Assume (A1)--(A3). For any $p\ge4$, there exists $C$ such that for all $\alpha\in[0,1/2]$, $\beta\in[0,1)$, $0\le l\le n\le K-1$, and $\nu\in L^{2p}(\Omega,\mathcal F_{t_l};H_N)$,
		\begin{align}
			&\|A^\alpha R_n\|_{\mathcal L(H_N)}
			+\|R_nA^\alpha\|_{\mathcal L(H_N)}
			\le C\tau^{-\alpha},\label{est-Rn}\\
			&\|\Pi_{n:l}\nu\|_{L^p(\Omega;H)}
			\le C\|\nu\|_{L^p(\Omega;H)},\label{Pi-nl}\\
			&\|\Pi_{n:l}\nu\|_{L^p(\Omega;\dot H^\beta)}
			\le C(1+\|x\|_\gamma^{q(q+1)})t_{n-l+1}^{-\beta/2}
			\|\nu\|_{L^{2p}(\Omega;H)}.\label{Pi-nl+}
		\end{align}
	\end{lm}
	
	\begin{proof}
		For any $u\in H_N$, take $v=R_nu$. By the definition \eqref{Rn} of $R_n$, we have $v+\tau Av-\tau P_NDF(X_{n+1})v=u$. The same arguments used to derive \eqref{an+} imply 
		\begin{align*}
			(1-K_3\tau)\|v\|^2+\tau\|v\|_1^2 \le (u,v)\le\|u\|\|v\|.
		\end{align*}
		By \eqref{aux-step-size}, we get
		\begin{align}\label{est-Rn-}
			\|R_n\|_{\mathcal L(H)}\le(1-K_3\tau)^{-1}\le 4/3, \quad
			\|A^{1/2} R_n\|_{\mathcal L(H)} \le \sqrt{4/3} \tau^{-1/2}.
		\end{align}
		By interpolation, we obtain the first term in \eqref{est-Rn} that
		$\|A^{\alpha} R_n\|_{\mathcal L(H)} \le C \tau^{-\alpha}.$
		Then, by the self-adjointness of $R_n$ and $A^\alpha$, we have
		\begin{align*}
			\|R_nA^\alpha u\|=&\ \sup_{\|v\|=1}|(R_nA^\alpha u,v)|=\sup_{\|v\|=1}|(A^\alpha u, R_n v)_{-1, 1}|=\sup_{\|v\|=1}|(u,A^\alpha R_nv)|\\
			\le & \|u\| \|A^\alpha R_n\|_{\mathcal L(H)} \le C\tau^{-\alpha}\|u\|.
		\end{align*}
		The above two estimates prove \eqref{est-Rn}.
		
		For $\nu\in L^{2p}(\Omega,\mathcal F_{t_l};H)$, set $Y_l^l=\nu$ and $Y_{j+1}^l=\Pi_{j:l}\nu$ for $j=l,\ldots,n$. Then $Y_j^l$ is $\mathcal F_{t_j}$-measurable and
		\begin{align}\label{Yl}
			Y_{j+1}^l = Y_j^l -\tau AY_{j+1}^l+\tau P_NDF(X_{j+1})Y_{j+1}^l+P_NDG(X_j)Y_j^l\Delta W_j.
		\end{align}
		Denote by $Z_j=P_NDG(X_j)Y_j^l\Delta W_j$, then $Y_{j+1}^l=R_j (Y_j^l + Z_j)$. 
		By BDG inequality, (A2), and \eqref{est-Rn-}, we get
		\begin{align*}
			\mathbb E\|Z_j\|^p
			& \le C\tau^{p/2}\mathbb E\|DG(X_j)Y_j^l\|_{\mathcal L_2^0}^p\le C\tau^{p/2}\mathbb E\|Y_j^l\|^p, \\
			(1-K_3^+\tau)^2 \|Y_{j+1}^l\|^2
			& \le\|Y_j^l+Z_j\|^2=\|Y_j^l\|^2+\|Z_j\|^2+2(Y_j^l,Z_j).
		\end{align*}
		Multiplying the above inequality by $(1-K_3^+\tau)^{2(j-l)}$, summing over $j=l,\ldots,k-1$, and taking the maximum over $l\le k\le m+1$, we obtain, for any $l\le m\le n$,
		\begin{align*}
			\max_{l\le k\le m+1}(1-K_3^+\tau)^{2(k-l)}\|Y_k^l\|^2& \le  \|\nu\|^2+\sum_{j=l}^m(1-K_3^+\tau)^{2(j-l)}\|Z_j\|^2\\
			& \quad +2\max_{l\le k\le m+1} \Big|\sum_{j=l}^{k-1}(1-K_3^+\tau)^{2(j-l)}(Y_j^l,Z_j)\Big|.
		\end{align*}
		From \eqref{aux-step-size}, (A2), and BDG and Young inequalities, we obtain
		\begin{align*}
			&\ \mathbb E\max_{l\le k\le m+1}\|Y_k^l\|^p\\
			& \le  C\mathbb E\|\nu\|^p + C \mathbb E \Big(\sum_{j=l}^m\|Z_j\|^2 \Big)^{p/2}+C\mathbb E\max_{l\le k\le m+1} \Big|\sum_{j=l}^{k-1}(1-K_3^+\tau)^{2(j-l)}(Y_j^l,Z_j) \Big|^{p/2}\\
			& \le  C\mathbb E\|\nu\|^p+C(m-l+1)^{p/2-1}\sum_{j=l}^m\mathbb E\|Z_j\|^p+ C\mathbb E \Big(\tau\sum_{j=l}^m\|DG(X_j)Y_j^l\|_{\mathcal L_2^0}^2\|Y_j^l\|^2 \Big)^{p/4}\\
			& \le  C\mathbb E\|\nu\|^p+C\tau\sum_{j=l}^m\mathbb E\|Y_j^l\|^p+C\mathbb E \Big(\max_{l\le k\le m+1}\|Y_k^l\|^2\cdot\tau\sum_{j=l}^m\|Y_j^l\|^2 \Big)^{p/4}\\
			& \le  C\mathbb E\|\nu\|^p+C\tau\sum_{j=l}^m\mathbb E\|Y_j^l\|^p+\frac12\mathbb E\max_{l\le k\le m+1}\|Y_k^l\|^p.
		\end{align*} 
		From the discrete Gronwall inequality, it follows that
		\begin{align}\label{est-Yl-max}
			\mathbb E\|Y_{n+1}^l\|^p\le\mathbb E\max_{l\le k\le n+1}\|Y_k^l\|^p \le C\mathbb E\|\nu\|^p.
		\end{align}
		This implies \eqref{Pi-nl}.
		
		Iterating \eqref{Yl} from $l$ to $n$, we write $Y_{n+1}^l=I_1+I_2+I_3$, with 
		\begin{align*}
			& I_1=S_\tau^{n-l+1}\nu, \quad 
			I_2=\tau\sum_{i=l}^nS_\tau^{n+1-i}P_NDF(X_{i+1})Y_{i+1}^l, \\
			& I_3=\sum_{i=l}^nS_\tau^{n+1-i}P_NDG(X_i)Y_i^l\Delta W_i.
		\end{align*}
		We estimate these terms successively in $L^p(\Omega;\dot H^\beta)$ for $\beta\in[0,1)$. By \eqref{est-stau}, we have
		\begin{align*}
			\|I_1\|_{L^p(\Omega;\dot H^\beta)}\le Ct_{n-l+1}^{-\beta/2}\|\nu\|_{L^p(\Omega;H)}.
		\end{align*}
		For $I_2$, applying \eqref{est-stau}, \eqref{est-fu}, H\"older inequality, \eqref{est-Xn}, and \eqref{est-Yl-max}, gives
		\begin{align*}
			\|I_2\|_{L^p(\Omega;\dot H^\beta)}
			& \le C\tau\sum_{i=l}^nt_{n+1-i}^{-\beta/2} (1+\|X_{i+1}\|_{L^{2pq}(\Omega;V)}^q)\|Y_{i+1}^l\|_{L^{2p}(\Omega;H)} \\
			& \le C(1+\|x\|_\gamma^{q(q+1)})t_{n-l+1}^{1-\beta/2}\|\nu\|_{L^{2p}(\Omega;H)}.
		\end{align*}
		For $I_3$, since $DG(X_i)Y_i^l$ is $\mathcal F_{t_i}$-measurable, discrete BDG inequality, \eqref{est-stau}, (A2), \eqref{est-Yl-max} yield
		\begin{align*}
			\|I_3\|^2_{L^p(\Omega;\dot H^\beta)}
			& \le C \tau\sum_{i=l}^n \|A^{\beta/2}S_\tau^{n+1-i}DG(X_i)Y_i^l\|_{L^p(\Omega;\mathcal L_2^0)}^2 
			\le C t_{n-l+1}^{1-\beta}\|\nu\|^2_{L^p(\Omega;H)}.
		\end{align*}
		Combining the above three estimates, we conclude \eqref{Pi-nl+}.
	\end{proof}
	
	The following lemma establishes a smoothing estimate for $\Pi_{n:l+1}R_l$.
	
	\begin{lm} 
		Assume (A1)--(A3). For any $p \ge 4$ and $\varrho \in [0,1/2)$,  there exists $C$ such that for all $0 \le l \le n\le K-1$ and $\nu \in  L^{2p}(\Omega,\mathcal{F}_{t_{l+1}};H_N)$,
		\begin{align} \label{lm-Pi-Rn}
			\|\Pi_{n:l+1}R_lA^\varrho\nu\|_{L^p(\Omega;H)}\le C(1+\|x\|_\gamma^{q(q+1)})t_{n+1-l}^{-\varrho}\|\nu\|_{L^{2p}(\Omega;H)}.
		\end{align}
	\end{lm}
	
	\begin{proof}
		The estimate \eqref{lm-Pi-Rn} for the case $l=n$ is followed by the convention $\Pi_{l:l+1}=I$ and the estimate \eqref{est-Rn}.
		For $0\le l<n\le K-1$, set
		\begin{align*}
			\widehat Y_{l+1}^l=S_\tau A^\varrho\nu,\qquad
			\widehat Y_{j+1}^l=\Pi_{j:l+1}S_\tau A^\varrho\nu,\quad j=l+1,\ldots,n.
		\end{align*}
		Then $\widehat Y_j^l$ is $\mathcal F_{t_j}$-measurable and, by \eqref{Pi-n},
		\begin{align*}
			\widehat Y_{j+1}^l
			=\widehat Y_j^l-\tau A\widehat Y_{j+1}^l
			+\tau P_NDF(X_{j+1})\widehat Y_{j+1}^l+P_NDG(X_j)\widehat Y_j^l\Delta W_j.
		\end{align*}
		Set $\widetilde Y_j^l=\widehat Y_j^l-S_\tau^{j-l}A^\varrho\nu$ and $Z_j=DG(X_j)\widehat Y_j^l\Delta W_j$. Since $S_\tau-I=-\tau AS_\tau$, we have $\widetilde Y_{l+1}^l=0$ and
		\begin{align*}
			\widetilde Y_{j+1}^l-\widetilde Y_j^l
			=-\tau A\widetilde Y_{j+1}^l+\tau P_NDF(X_{j+1})\widetilde Y_{j+1}^l+\tau P_NDF(X_{j+1})S_\tau^{j+1-l}A^\varrho\nu+Z_j.
		\end{align*}
		By BDG inequality and (A2), we get
		$\mathbb E\|Z_j\|^p \le C\tau^{p/2}\mathbb E\|\widehat Y_j^l\|^p.$
		Testing the above equation by $2\widetilde Y_{j+1}^l$, using \eqref{est-fu} and Young inequality, we obtain
		\begin{align*}
			&\ \|\widetilde Y_{j+1}^l\|^2-\|\widetilde Y_j^l\|^2
			+\|\widetilde Y_{j+1}^l-\widetilde Y_j^l\|^2+2\tau\|\widetilde Y_{j+1}^l\|_1^2 - 2(\widetilde Y_j^l,Z_j) \\
			&\le 2K_3^+\tau\|\widetilde Y_{j+1}^l\|^2
			+2\tau(P_NDF(X_{j+1})S_\tau^{j+1-l}A^\varrho\nu,\widetilde Y_{j+1}^l)+2(\widetilde Y_{j+1}^l-\widetilde Y_j^l,Z_j) \\
			&\le (2K_3^++1)\tau\|\widetilde Y_{j+1}^l\|^2
			+\tau\|P_NDF(X_{j+1})S_\tau^{j+1-l}A^\varrho\nu\|^2+\|\widetilde Y_{j+1}^l-\widetilde Y_j^l\|^2+\|Z_j\|^2.
		\end{align*}
		Let $\theta=1-(2K_3^++1)\tau$. Multiplying the above inequality by $\theta^{j-l-1}$, summing over $j=l+1,\ldots,k-1$, we obtain, for any $l+1\le m\le n$,
		\begin{align*}
			& \max_{l+1\le k\le m+1}\theta^{k-l-1}\|\widetilde Y_k^l\|^2\\
			&\le \tau\sum_{j=l+1}^m\theta^{j-l-1}\|P_NDF(X_{j+1})S_\tau^{j+1-l}A^\varrho\nu\|^2
			+\sum_{j=l+1}^m\theta^{j-l-1}\|Z_j\|^2\\
			&\quad+2\max_{l+1\le k\le m+1}\Big|\sum_{j=l+1}^{k-1}
			\theta^{j-l-1}(\widetilde Y_j^l,Z_j)\Big|.
		\end{align*}
		By \eqref{aux-step-size}, we get $1/2\le\theta<1$. Hence $\theta^{-(m-l)}\le e^{2(2K_3^++1)T}$. Since $\widetilde Y_j^l$ is $\mathcal F_{t_j}$-measurable and $\mathbb E[Z_j\mid\mathcal F_{t_j}]=0$,  discrete BDG and Young inequalities yield
		\begin{align*}
			&\ \mathbb E\max_{l+1\le k\le m+1}
			\Big|\sum_{j=l+1}^{k-1}\theta^{j-l-1}(\widetilde Y_j^l,Z_j)\Big|^{p/2}\\
			&\le C\mathbb E\Big(\sum_{j=l+1}^m|(\widetilde Y_j^l,Z_j)|^2\Big)^{p/4}
			\le C\mathbb E\Big(\max_{l+1\le k\le m+1}\|\widetilde Y_k^l\|^2
			\sum_{j=l+1}^m\|Z_j\|^2\Big)^{p/4}\\
			&\le \varepsilon\mathbb E\max_{l+1\le k\le m+1}\|\widetilde Y_k^l\|^p
			+C_\varepsilon\mathbb E\Big(\sum_{j=l+1}^m\|Z_j\|^2\Big)^{p/2},
		\end{align*}
		for arbitrary $\varepsilon>0$ and certain $C_\varepsilon>0$.
		Choosing $\varepsilon$ sufficiently small and applying Minkowski inequality, we obtain
		\begin{align*}
			&\ \Big(\mathbb E\max_{l+1\le k\le m+1}\|\widetilde Y_k^l\|^p\Big)^{2/p}\\
			&\le C\tau\sum_{j=l+1}^{m}\|P_NDF(X_{j+1})S_\tau^{j+1-l}A^\varrho\nu\|_{L^p(\Omega;H)}^2
			+C\sum_{j=l+1}^{m}\|Z_j\|_{L^p(\Omega;H)}^2\\
			&\le C\tau\sum_{j=l+1}^{m}\Big(\mathbb E\max_{l+1\le k\le j}\|\widetilde Y_k^l\|^p\Big)^{2/p}
			+C\tau\sum_{j=l+1}^{m}\|S_\tau^{j-l}A^\varrho\nu\|_{L^p(\Omega;H)}^2\\
			&\quad+C\tau\sum_{j=l+1}^{m}\|DF(X_{j+1})S_\tau^{j+1-l}A^\varrho\nu\|_{L^p(\Omega;H)}^2.
		\end{align*}
		By \eqref{est-stau}, \eqref{est-fu}, H\"older inequality, \eqref{emb} and \eqref{est-Xn}, we have
		\begin{align*}
			\|S_\tau^{j-l}A^\varrho\nu\|_{L^{2p}(\Omega;H)}
			&\le Ct_{j-l}^{-\varrho}\|\nu\|_{L^{2p}(\Omega;H)},\\
			\|DF(X_{j+1})S_\tau^{j+1-l}A^\varrho\nu\|_{L^p(\Omega;H)}
			&\le C(1+\|x\|_\gamma^{q(q+1)})t_{j+1-l}^{-\varrho}\|\nu\|_{L^{2p}(\Omega;H)}.
		\end{align*}
		When $0\le\varrho<1/2$, it is clear that 
		$\tau\sum_{j=l+1}^{m}(t_{j-l}^{-2\varrho}+t_{j+1-l}^{-2\varrho})\le \frac{2t_{m-l}^{1-2\varrho}}{1-2\varrho}.$
		Combining this with $\widetilde Y_{l+1}^l=0$, we obtain, for $l+1\le m\le n$,
		\begin{align*}
			&\ \Big(\mathbb E\max_{l+1\le k\le m+1}\|\widetilde Y_k^l\|^p\Big)^{2/p}\\*
			&\le C(1+\|x\|_\gamma^{q(q+1)})^2t_{n-l}^{1-2\varrho}\|\nu\|_{L^{2p}(\Omega;H)}^2
			+C\tau\sum_{j=l+2}^{m}\Big(\mathbb E\max_{l+1\le k\le j}\|\widetilde Y_k^l\|^p\Big)^{2/p}.
		\end{align*}
		From the discrete Gronwall inequality, it follows that
		\begin{equation*}
		\mathbb E\max_{l+1\le k\le n+1}\|\widetilde Y_k^l\|^p 
			\le C(1+\|x\|_\gamma^{q(q+1)})^p t_{n-l}^{p(1-2\varrho)/2} \|\nu\|_{L^{2p}(\Omega;H)}^p.
		\end{equation*}
		By the definition of $\widetilde Y_{n+1}^l$ and \eqref{est-stau}, we have
		\begin{align}
			\|\Pi_{n:l+1}S_\tau A^\varrho\nu\|_{L^p(\Omega;H)}
			&\le C(1+\|x\|_\gamma^{q(q+1)})t_{n+1-l}^{-\varrho}\|\nu\|_{L^{2p}(\Omega;H)}.\label{est-Pi-Stau}
		\end{align}
		
		By the definitions of $R_l$ and $S_\tau$, we have
		\begin{align*}
			(R_l-S_\tau)A^\varrho\nu
			&=S_\tau(S_\tau^{-1}-R_l^{-1})R_lA^\varrho\nu
			=\tau S_\tau P_NDF(X_{l+1})R_lA^\varrho\nu.
		\end{align*}
		By \eqref{est-Rn} and \eqref{est-stau}, $(R_l-S_\tau)A^\varrho\nu\in L^{2p}(\Omega,\mathcal F_{t_{l+1}};H)$. Applying \eqref{Pi-nl}, \eqref{est-fu}, H\"older inequality and \eqref{est-Xn}, we get
		\begin{align*}
			&\ \|\Pi_{n:l+1}(R_l-S_\tau)A^\varrho\nu\|_{L^p(\Omega;H)}
			\le C(1+\|x\|_\gamma^{q(q+1)})\tau^{1-\varrho}\|\nu\|_{L^{2p}(\Omega;H)}.
		\end{align*}
		Combining this estimate with \eqref{est-Pi-Stau}, we conclude that
		\begin{align*}
			\|\Pi_{n:l+1}R_lA^\varrho\nu\|_{L^p(\Omega;H)}
			&\le C(1+\|x\|_\gamma^{q(q+1)})t_{n+1-l}^{-\varrho}\|\nu\|_{L^{2p}(\Omega;H)}.
		\end{align*}
		Thus the proof is completed.
	\end{proof}

	\subsection{Malliavin estimates for auxiliary process}
	
	For any $h\in H_N$ and $\alpha\in[0,1)$, denote by $\eta_n^{A^\alpha h}=DX_n(A^\alpha h)$ the first-order derivative of $X_n$ with respect to its initial value along the direction $A^\alpha h$. Then $\eta_0^{A^\alpha h}=A^\alpha h$ and 
	\begin{align*}
		\eta_{n+1}^{A^{\alpha}h} = S_{\tau}\eta_n^{A^{\alpha}h} + \tau S_{\tau}P_NDF(X_{n+1})\eta_{n+1}^{A^{\alpha}h} + S_{\tau}P_NDG(X_{n})\eta_n^{A^{\alpha}h}\Delta W_n.
	\end{align*}
	Thus we have $\eta_{n+1}^{A^{\alpha}h} = \Pi_n\eta_n^{A^{\alpha}h}$.
	
	The first result studies a priori estimates of the Malliavin derivatives $\mathcal D_s X_{n+1}$.
	
	\begin{lm}
		Assume (A1)--(A3). For any $p \ge 2$ and $\alpha \in [0,1)$, there exists $C$ such that for all $0\le n\le K-1$ and a.e. $s \in [0,T]$,
		\begin{align}
			\|\mathcal D_sX_{n+1}\|_{L^p(\Omega;\mathcal L_2^0)}& \le  C(1+\|x\|_1),\label{est-Malliavin-Xn-L2}\\
			\|\mathcal D_sX_{n+1}\|_{L^p(\Omega;\mathcal L_2^\alpha)}& \le  C(1+\|x\|_\gamma^{q(q+1)+1}).\label{est-Malliavin-Xn-alpha}
		\end{align}
	\end{lm}
	
	\begin{proof}
		Taking Malliavin derivative of \eqref{bem+} along a direction $u \in  U_0$, we obtain, for a.e. $s \in (0,t_j]$,
		\begin{align*}
			\mathcal D_s^uX_{j+1}=\mathcal D_s^uX_j-\tau A\mathcal D_s^uX_{j+1}+\tau P_NDF(X_{j+1})\mathcal D_s^uX_{j+1}+P_NDG(X_j)\mathcal D_s^uX_j\Delta W_j,
		\end{align*}
		and for a.e. $s \in (t_j,t_{j+1}]$,
		\begin{align*}
			\mathcal D_s^uX_{j+1}=-\tau A\mathcal D_s^uX_{j+1}+\tau P_NDF(X_{j+1})\mathcal D_s^uX_{j+1}+P_NG(X_j)u.
		\end{align*}
		Moreover, $\mathcal D_sX_{j+1}=0$ for a.e. $s>t_{j+1}$.
		
		For $0\le n\le K-1$ and a.e. $s \in (0,t_{n+1}]$, choose $k \in \{0,\ldots,n\}$ such that $s \in (t_k,t_{k+1}]$. Since $X_i$ is $\mathcal F_{t_i}$-measurable, we have
		$\mathcal D_sX_i=0$, $0\le i\le k$.
		By the definition \eqref{Rn} of $R_k$, we obtain
		\begin{align*}
			\mathcal D_sX_{k+1}=R_kP_NG(X_k),\quad \mathcal D_sX_{i+1}=R_i(\mathcal D_sX_i+P_NDG(X_i)\mathcal D_sX_i\Delta W_i), 
		\end{align*}
		$k+1\le i\le n$.
		Consequently,
		$\mathcal D_sX_{n+1}=\Pi_{n:k+1}R_kP_NG(X_k)$.
		By \eqref{est-Rn-}, we have
		\begin{align*}
			& (1-K_3^+\tau)^2\|\mathcal D_sX_{i+1}\|_{\mathcal L_2^0}^2 \\
			& =  (1-K_3^+\tau)^2\|R_i(\mathcal D_sX_i+P_NDG(X_i)\mathcal D_sX_i\Delta W_i)\|_{\mathcal L_2^0}^2\\
			& \le  \|\mathcal D_sX_i+P_NDG(X_i)\mathcal D_sX_i\Delta W_i\|_{\mathcal L_2^0}^2\\
			& =  \|\mathcal D_sX_i\|_{\mathcal L_2^0}^2+\|P_NDG(X_i)\mathcal D_sX_i\Delta W_i\|_{\mathcal L_2^0}^2+2(\mathcal D_sX_i,P_NDG(X_i)\mathcal D_sX_i\Delta W_i)_{\mathcal L_2^0}.
		\end{align*}
		Multiplying the above inequality by $(1-K_3^+\tau)^{2(i-k-1)}$ and summing over $i=k+1,\ldots,j-1$, we obtain, by BDG inequality and Young inequality as in the proof of \eqref{Pi-nl}, for any $k\le m\le n$,
		\begin{align*}
			&\ \mathbb E\max_{k+1\le i\le m+1}\|\mathcal D_sX_i\|_{\mathcal L_2^0}^p\\
			& \le  C\mathbb E\|R_kP_NG(X_k)\|_{\mathcal L_2^0}^p+C\tau\sum_{i=k+1}^{m}\mathbb E\|\mathcal D_sX_i\|_{\mathcal L_2^0}^p+C\mathbb E\Big(\tau\sum_{i=k+1}^{m}\|\mathcal D_sX_i\|_{\mathcal L_2^0}^4\Big)^{p/4}\\
			& \le  C\mathbb E\|R_kP_NG(X_k)\|_{\mathcal L_2^0}^p+C\tau\sum_{i=k+1}^{m}\mathbb E\|\mathcal D_sX_i\|_{\mathcal L_2^0}^p+\frac12\mathbb E\max_{k+1\le i\le m+1}\|\mathcal D_sX_i\|_{\mathcal L_2^0}^p.
		\end{align*}
		By the discrete Gronwall inequality, \eqref{est-Rn-}, (A2), and the $\dot H^1$-moment estimate used in the proof of \eqref{est-Xn}, we obtain \eqref{est-Malliavin-Xn-L2}.
		
		For any $0\le n\le K-1$ and a.e. $s\in(0,t_{n+1}]$, let $\lfloor s\rfloor$ denote the grid index satisfying $t_{\lfloor s\rfloor}<s\le t_{\lfloor s\rfloor+1}$. Taking the Malliavin derivative of \eqref{bem-sum}, we write
		$\mathcal D_sX_{n+1}=J_1+J_2+J_3$, with  
		\begin{align*}
			&J_1=S_\tau^{n+1-\lfloor s\rfloor}P_NG(X_{\lfloor s\rfloor}),\quad J_2=\tau\sum_{i=\lfloor s\rfloor}^{n}S_\tau^{n+1-i}P_NDF(X_{i+1})\mathcal D_sX_{i+1},\\
			&J_3u=\sum_{i=\lfloor s\rfloor+1}^{n}S_\tau^{n+1-i}P_NDG(X_i)\mathcal D_s^uX_i\Delta W_i,\qquad u\in U_0.
		\end{align*}
		By (A2), \eqref{est-stau}, and the $\dot H^1$-moment estimate used in the proof of \eqref{est-Xn}, we have
		\begin{align*}
			\|J_1\|_{L^p(\Omega;\mathcal L_2^\alpha)}
			\le C(1+\|x\|_1).
		\end{align*}
		For $J_2$, applying \eqref{est-stau}, \eqref{est-fu}, \eqref{est-Xn}, \eqref{est-Malliavin-Xn-L2}, and H\"older inequality gives
		\begin{align*}
			\|J_2\|_{L^p(\Omega;\mathcal L_2^\alpha)}
			& \le C\tau\sum_{i=\lfloor s\rfloor}^{n}t_{n+1-i}^{-\alpha/2}
			(1+\|X_{i+1}\|_{L^{2pq}(\Omega;V)}^q)
			\|\mathcal D_sX_{i+1}\|_{L^{2p}(\Omega;\mathcal L_2^0)} \\
			&\le C(1+\|x\|_\gamma^{q(q+1)})(1+\|x\|_1)
			t_{n+1-\lfloor s\rfloor}^{1-\alpha/2}.
		\end{align*}
		For $J_3$, note that $\mathcal D_sX_i$ is $\mathcal F_{t_i}$-measurable for $i\ge\lfloor s\rfloor+1$. Moreover, by (A2),
		$\sum_{j=1}^{\infty}\|DG(X_i)\mathcal D_s^{\sqrt{q_j}\,\varphi_j}X_i\|_{\mathcal L_2^0}^2
		\le C\|\mathcal D_sX_i\|_{\mathcal L_2^0}^2$.
		Thus, applying discrete BDG inequality and using \eqref{est-stau} and \eqref{est-Malliavin-Xn-L2}, we obtain
		\begin{align*}
			\|J_3\|_{L^p(\Omega;\mathcal L_2^\alpha)}
			\le C \Big(\tau\sum_{i=\lfloor s\rfloor+1}^{n}t_{n+1-i}^{-\alpha} \|\mathcal D_sX_i\|_{L^p(\Omega;\mathcal L_2^0)}^2 \Big)^{1/2} \le C(1+\|x\|_1)t_{n+1-\lfloor s\rfloor}^{(1-\alpha)/2}.
		\end{align*}
		Combining the three estimates above, we conclude \eqref{est-Malliavin-Xn-alpha}.  
	\end{proof}
	
	The next result investigates estimates for the composition of the Malliavin derivative and $R_l$ or $\Pi_{n:l}$. Here and below, for a random operator $L\in\mathcal L(H_N)$ and an $\mathcal L_2^0$-valued random variable $B$, we adopt the following notation
	\begin{align*}
		(\mathcal D_sL)B:=\sum_{j=1}^{\infty}
		(\mathcal D_s^{\sqrt{q_j}\,\varphi_j}L)(B\sqrt{q_j}\,\varphi_j),\quad
		\mathcal D_sB:=\sum_{j=1}^{\infty}
		\mathcal D_s^{\sqrt{q_j}\,\varphi_j}(B\sqrt{q_j}\,\varphi_j),
	\end{align*}
	whenever the corresponding series converge in $L^2(\Omega;H)$.
	
	The following  lemma establishes uniform Malliavin-derivative estimates for the discrete resolvent and variational propagation operators, including the smoothing bound needed to control the stochastic terms in the regularity analysis of the discrete Kolmogorov functional. 
	\begin{lm}\label{lm-Malliavin-Pi}
		Assume (A1)--(A3). For any $p \ge 2$, there exists $C$ such that for all $0\le l\le n\le K-1$, $s \in (t_l,t_{l+1})$, $\nu \in  L^{6p}(\Omega,\mathcal{F}_{t_{l+1}};H_N)$, and $B_l\in L^{24}(\Omega,\mathcal F_{t_l};\mathcal L_2^0)$,
		\begin{align}
			&\|(\mathcal D_sR_l)\nu\|_{L^p(\Omega;\mathcal L_2^0)}\le C(1+\|x\|_\gamma^{2q^2+q})\tau^{1-d/8}\|\nu\|_{L^{3p}(\Omega;H)}, \label{est-DRn} \\
			& \|(\mathcal D_s\Pi_{n:l+1})\nu\|_{L^p(\Omega;\mathcal L_2^0)}\le C(1+\|x\|_\gamma^{3q^2+2q})\|\nu\|_{L^{6p}(\Omega;H)}, \label{est-DPi} \\
			& \|(\mathcal D_s\Pi_{n:l+1})(R_lB_l)\|_{L^4(\Omega;H)}\notag\\
			&\le C(1+\|x\|_\gamma^{3q^2+2q})
			\Big[ \Big(\tau\sum_{j=2}^{n+1-l}t_j^{-d/4} \Big)^{1/2}
			+t_{n+1-l}^{1/2} \Big]\|B_l\|_{L^{24}(\Omega;\mathcal L_2^0)}.\label{est-DPi-HS}
		\end{align}
	\end{lm}
	
	\begin{proof}

		For any $w\in U_0$, taking the Malliavin derivative of $(I+\tau A-\tau P_NDF(X_{l+1}))R_l=I$ along $w$, we obtain for a.e. $s\in(t_l,t_{l+1})$,
		\begin{align*}
			(I+\tau A-\tau P_NDF(X_{l+1}))(\mathcal D_s^wR_l)\nu
			=\tau P_ND^2F(X_{l+1})(\mathcal D_s^wX_{l+1},R_l\nu).
		\end{align*}
		Therefore,
		\begin{align*}
			(\mathcal D_s^wR_l)\nu=\tau R_lP_ND^2F(X_{l+1})(\mathcal D_s^wX_{l+1},R_l\nu).
		\end{align*}
		By \eqref{est-Rn-}, \eqref{est-Rn}, (A1), and the Sobolev embedding $\dot H^{d/4}\hookrightarrow L^4(\mathcal O)$, we obtain
		\begin{align*}
			\|(\mathcal D_sR_l)\nu\|_{\mathcal L_2^0}
			& \le  C\tau(1+\|X_{l+1}\|_V^{q-1})\|\mathcal D_sX_{l+1}\|_{\mathcal L_2^{d/4}}\|R_l\nu\|_{d/4}\\
			& \le  C\tau^{1-d/8}(1+\|X_{l+1}\|_V^{q-1})\|\mathcal D_sX_{l+1}\|_{\mathcal L_2^{d/4}}\|\nu\|.
		\end{align*}
		Consequently, by H\"older inequality, \eqref{est-Xn}, and \eqref{est-Malliavin-Xn-alpha}, we have
		\begin{align*}
			\|(\mathcal D_sR_l)\nu\|_{L^p(\Omega;\mathcal L_2^0)}
			& \le  C \tau^{1-d/8} (1+\|x\|_\gamma^{2q^2+q})\|\nu\|_{L^{3p}(\Omega;H)}.
		\end{align*}
		This shows \eqref{est-DRn}.
		
		To prove \eqref{est-DPi}, let $Y_{l+1}^l=\nu$ and $Y_{j+1}^l=\Pi_{j:l+1}\nu$ for $j=l+1,\ldots,n$, and define an operator $Z_j^l:U_0\to H_N$ by $Z_j^lu=(\mathcal D_s^u\Pi_{j-1:l+1})\nu$, $u \in  U_0,\ j=l+1,\ldots,n+1$.
		By \eqref{Yl}, the sequence $Y_j^l$ satisfies
		\begin{align*}
			Y_{j+1}^l-Y_j^l=-\tau AY_{j+1}^l+\tau P_NDF(X_{j+1})Y_{j+1}^l+P_NDG(X_j)Y_j^l\Delta W_j.
		\end{align*}
		Taking the Malliavin derivative of the propagation operators in the above equation while keeping the input direction $\nu$ fixed, we obtain
		\begin{align}
			Z_{j+1}^lu-Z_j^lu& =  -\tau AZ_{j+1}^lu+\tau P_NDF(X_{j+1})Z_{j+1}^lu+\tau P_ND^2F(X_{j+1})(Y_{j+1}^l,\mathcal D_s^uX_{j+1}) \nonumber \\
			& \quad +P_NDG(X_j)Z_j^lu\Delta W_j+P_ND^2G(X_j)(Y_j^l,\mathcal D_s^uX_j)\Delta W_j.  \label{Malliavin-Pi-equation} 
		\end{align}
		Utilizing the operator $R_j$ defined in \eqref{Rn}, we get
		\begin{align*}
			Z_{j+1}^lu
			& =\Pi_j(Z_j^lu)+\tau R_jP_ND^2F(X_{j+1})(Y_{j+1}^l,\mathcal D_s^uX_{j+1}) \\
			& \quad +R_jP_ND^2G(X_j)(Y_j^l,\mathcal D_s^uX_j)\Delta W_j.
		\end{align*}
		Testing \eqref{Malliavin-Pi-equation} by $Z_{j+1}^l$ in $\mathcal L_2^0$-norm, applying \eqref{est-fu} and Young inequality, we obtain
		\begin{align*}
			&\ (1-(2K_3^++1)\tau)\|Z_{j+1}^l\|_{\mathcal L_2^0}^2-\|Z_j^l\|_{\mathcal L_2^0}^2\\
			& \le  C\tau\|P_ND^2F(X_{j+1})(Y_{j+1}^l,\mathcal D_sX_{j+1})\|_{\mathcal L_2^0}^2 \\
			& \quad + \|(P_NDG(X_j)Z_j^l+P_ND^2G(X_j)(Y_j^l,\mathcal D_sX_j))\Delta W_j\|_{\mathcal L_2^0}^2\\
			& \quad +2(Z_j^l,(P_NDG(X_j)Z_j^l+P_ND^2G(X_j)(Y_j^l,\mathcal D_sX_j))\Delta W_j)_{\mathcal L_2^0}.
		\end{align*} 
		Multiplying the preceding inequality by $(1-(2K_3^++1)\tau)^{j-l-1} (\le e^{2(2K_3^++1)T}$ by \eqref{aux-step-size}), summing over $j=l+1,\ldots,n$, and applying the above estimate, (A2), BDG, Young, and discrete Gronwall inequalities, we obtain
		\begin{align*}
			\|Z_{n+1}^l\|_{L^p(\Omega;\mathcal L_2^0)}\le C(\mathcal{J}_1+\mathcal{J}_2),
		\end{align*}
		where
		\begin{align*} \mathcal{J}_1&=\Big(\tau\sum_{j=l+1}^{n}\|P_ND^2F(X_{j+1})(Y_{j+1}^l,\mathcal D_sX_{j+1})\|_{L^p(\Omega;\mathcal L_2^0)}^2\Big)^{1/2},\\
			\mathcal{J}_2&=\Big(\sum_{j=l+1}^{n}\|P_ND^2G(X_j)(Y_j^l,\mathcal D_sX_j)\Delta W_j\|_{L^p(\Omega;\mathcal L_2^0)}^2\Big)^{1/2}.
		\end{align*}
		
		For $\mathcal{J}_1$, by (A1), H\"older inequality, and the Sobolev embedding $\dot H^{d/4}\hookrightarrow L^4(\mathcal O)$, \eqref{est-Xn}, \eqref{Pi-nl+}, and \eqref{est-Malliavin-Xn-alpha}, we have
		\begin{align*}
			&\|P_ND^2F(X_{j+1})(Y_{j+1}^l,\mathcal D_sX_{j+1})\|_{L^p(\Omega;\mathcal L_2^0)}\\
			&\le C(1+\|X_{j+1}\|_{L^{3p(q-1)}(\Omega;V)}^{q-1})
			\|Y_{j+1}^l\|_{L^{3p}(\Omega;\dot H^{d/4})}\|\mathcal D_sX_{j+1}\|_{L^{3p}(\Omega;\mathcal L_2^{d/4})} \\
			&\le C(1+\|x\|_\gamma^{3q^2+2q})t_{j-l}^{-d/8}
			\|\nu\|_{L^{6p}(\Omega;H)}.
			\end{align*}
		Consequently, since $d<4$, we obtain
		\begin{align*}
			\mathcal J_1
			&\le C(1+\|x\|_\gamma^{3q^2+2q})
			\Big(\tau\sum_{j=l+1}^{n}t_{j-l}^{-d/4}\Big)^{1/2}
			\|\nu\|_{L^{6p}(\Omega;H)}\\
			&\le C(1+\|x\|_\gamma^{3q^2+2q})
			t_{n-l}^{1/2-d/8}\|\nu\|_{L^{6p}(\Omega;H)}.
		\end{align*}
		For $\mathcal{J}_2$, both $Y_j^l$ and $\mathcal D_sX_j$ are $\mathcal F_{t_j}$-measurable. By the conditional Gaussian moment estimate, (A2), H\"older inequality, \eqref{Pi-nl} and \eqref{est-Malliavin-Xn-L2}, we get
		\begin{align*}
			\mathcal{J}_2
			& \le C(\tau\sum_{j=l+1}^{n}\|Y_j^l\|_{L^{2p}(\Omega;H)}^2
			\|\mathcal D_sX_j\|_{L^{2p}(\Omega;\mathcal L_2^0)}^2)^{1/2} \le C(1+\|x\|_1)t_{n-l}^{1/2}\|\nu\|_{L^{2p}(\Omega;H)}.
		\end{align*}
		Combining these two estimates above, we conclude \eqref{est-DPi}.
		
		Let $Y_j^l=\Pi_{j-1:l+1}R_lB_l$, $l+1\le j\le n+1$. By the energy estimate in the proof of \eqref{est-Malliavin-Xn-L2} and the smoothing argument in \eqref{est-Malliavin-Xn-alpha}, we get
		\begin{align*}
			\|Y_j^l\|_{L^8(\Omega;\mathcal L_2^0)}&\le C\|B_l\|_{L^8(\Omega;\mathcal L_2^0)},\\
			\|Y_j^l\|_{L^{12}(\Omega;\mathcal L_2^{d/4})}
			&\le C(1+\|x\|_\gamma^{q(q+1)})t_{j-l}^{-d/8}\|B_l\|_{L^{24}(\Omega;\mathcal L_2^0)}.
		\end{align*}
		Let $\mathcal Z_j^l=(\mathcal D_s\Pi_{j-1:l+1})(R_lB_l)$, then $\mathcal Z_{l+1}^l=0$ and for $l+1\le j\le n$,
		\begin{equation}\label{eq-Malliavin-PiRl}
			\begin{aligned}
				\mathcal Z_{j+1}^l
				&=\Pi_j\mathcal Z_j^l+\tau R_jP_ND^2F(X_{j+1})(Y_{j+1}^l,\mathcal D_sX_{j+1}) \notag \\
				& \quad + R_jP_ND^2G(X_j)(Y_j^l,\mathcal D_sX_j)\Delta W_j.
			\end{aligned}
		\end{equation}
		By (A1), (A2), $\dot H^{d/4}\hookrightarrow L^4(\mathcal O)$, H\"older inequality and \eqref{est-Xn}, we obtain from \eqref{est-Malliavin-Xn-alpha} with $\alpha=d/4$ and \eqref{est-Malliavin-Xn-L2} that
		\begin{align*}
			& \|P_ND^2F(X_j)(Y_j^l,\mathcal D_sX_j)\|_{L^4(\Omega;H)}\\
			&\le C(1+\|X_j\|_{L^{12(q-1)}(\Omega;V)}^{q-1})
			\|Y_j^l\|_{L^{12}(\Omega;\mathcal L_2^{d/4})}\|\mathcal D_sX_j\|_{L^{12}(\Omega;\mathcal L_2^{d/4})}\\
			&\le C(1+\|x\|_\gamma^{3q^2+2q})t_{j-l}^{-d/8}\|B_l\|_{L^{24}(\Omega;\mathcal L_2^0)},\\
			& \|D^2G(X_j)(Y_j^l,\mathcal D_sX_j)\|_{L^4(\Omega;\mathcal L_2^0)}
			\le C(1+\|x\|_1)\|B_l\|_{L^8(\Omega;\mathcal L_2^0)}.
		\end{align*}
		By \eqref{est-fu}, (A2), Young inequality, and the above two estimates, we get
		\begin{align*}
			&(1-(2K_3^++1)\tau)\|\mathcal Z_{j+1}^l\|_{L^4(\Omega;H)}^2\\
			&\le(1+C\tau)\|\mathcal Z_j^l\|_{L^4(\Omega;H)}^2
			+C\tau(1+\|x\|_\gamma^{6q^2+4q})(t_{j+1-l}^{-d/4}+1)\|B_l\|_{L^{24}(\Omega;\mathcal L_2^0)}^2.
		\end{align*}
		By the discrete Gronwall inequality, we obtain \eqref{est-DPi-HS}.
	\end{proof}

	\section{Regularity of BKE} 
	\label{sec4}
	
	In this section, we establish high-order regularity estimates for the solution to the BKE associated with the SGA \eqref{Galerkin}. 
	
	For any $\phi  \in  \mathcal{C}_b^2(H; \mathbb R)$, define
	$U^N(t,x) = \mathbb{E} \phi (X^N(t,x))$, $(t, x) \in [0, T] \times H_N$.
	Then $U^N$ satisfies the following BKE:
	\begin{align*}
		&\frac{\partial U^N(t,x)}{\partial t}
		= (DU^N(t,x), -Ax + P_NF(x))\\ 
		&\quad+ \frac{1}{2}\operatorname{Tr}\{ D^2U^N(t,x) (P_NG(x) Q^{\frac{1}{2}})(P_NG(x) Q^{\frac{1}{2}})^* \}.
	\end{align*}
	$(t, x) \in (0, T] \times H_N$, with $U^N(0,x)=\phi(x)$ for all $x\in H_N$.
	For any fixed $N\ge1$, the mappings $P_NF:H_N\to H_N$ and $P_NG:H_N\to\mathcal L_2(U_0,H_N)$ are twice continuously differentiable. By the differentiability of the finite-dimensional solution with respect to its initial value and the corresponding moment estimates, $U^N\in\mathcal C^{1,2}((0, T]\times H_N;\mathbb R)$.
	The main objective of this section is to establish sharp a priori estimates for the first- and second-order Fr\'echet derivatives $DU^N(t,x)$ and $D^2U^N(t,x)$, respectively, with respect to the initial value $x$.
	
	In the next two parts, we first establish regularity estimates for the first- and second-order Fr\'echet derivatives of the auxiliary functional $U^\tau(t_n,\cdot)$ defined in \eqref{Utau} and then transfer these estimates to $U^N(t,\cdot)$ by the strong convergence of the discrete auxiliary process \eqref{bem} to the solution of Eq.\ \eqref{Galerkin}.  
	
	\subsection{Regularity estimates of auxiliary functional}
	
	In this part, we will develop estimates for $DU^\tau(t_{n+1}, \cdot)$ and $D^2U^\tau(t_{n+1}, \cdot)$.
	
	Define an auxiliary sequence $\{\tilde\eta_n^{A^\alpha h}\}_{n=0}^K$ by $\tilde\eta_n^{A^\alpha h}=\eta_n^{A^\alpha h}-S_\tau^nA^\alpha h$. Then $\tilde\eta_0^{A^\alpha h}=0$. By the definitions of $R_n$ and $S_\tau$, we have
	\begin{align*}
		R_n-S_\tau=R_n(S_\tau^{-1}-R_n^{-1})S_\tau=\tau R_nP_NDF(X_{n+1})S_\tau.
	\end{align*}
	Using $\eta_{n+1}^{A^\alpha h}=\Pi_n\eta_n^{A^\alpha h}$ and the linearity of $\Pi_n$, we obtain
	\begin{align}
		\tilde\eta_{n+1}^{A^\alpha h}& =  \Pi_n(\tilde\eta_n^{A^\alpha h}+S_\tau^nA^\alpha h)-S_\tau^{n+1}A^\alpha h\notag\\
		& =  \Pi_n\tilde\eta_n^{A^\alpha h}+(R_n-S_\tau)S_\tau^nA^\alpha h+R_nP_NDG(X_n)S_\tau^nA^\alpha h\Delta W_n\notag\\
		& =  \Pi_n\tilde\eta_n^{A^\alpha h}+\tau R_nP_NDF(X_{n+1})S_\tau^{n+1}A^\alpha h+R_nP_NDG(X_n)S_\tau^nA^\alpha h\Delta W_n.\label{eta-tilde-n}
	\end{align}
	By $\eta_{n+1}^{A^\alpha h}=\Pi_{n:0}A^\alpha h$ and inductively on $0\le l\le n$ in \eqref{eta-tilde-n}, we get
	\begin{align*}
		\tilde\eta_{n+1}^{A^\alpha h}
		& =  \tau\sum_{l=0}^{n}\Pi_{n:l+1}R_lP_NDF(X_{l+1})S_\tau^{l+1}A^\alpha h
		+ \sum_{l=0}^{n} \Pi_{n:l+1}R_lP_NDG(X_l)S_\tau^lA^\alpha h\Delta W_l.
	\end{align*}
	
	We begin with the following regularity estimate for $\eta_{n+1}^{A^\lambda h}$.
	
	\begin{lm}\label{lm-est-eta-n}
		Assume (A1)--(A3). For any $p \ge 2$ and $\lambda,\rho \in [0,1/2)$, there exists $C$ such that for all $0\le n\le K-1$ and $h \in H_N$,
		\begin{align}\label{est-eta-n}
			\begin{aligned}
				\|A^\rho\eta_{n+1}^{A^\lambda h}\|_{L^p(\Omega;H)}\le&\ C(1+t_{n+1}^{-(\lambda+\rho)}+\|x\|_\gamma^{3q(q+1)/2})\|h\|\\
				& \quad +C\tau^{1/2}(1+t_{n+1}^{-\rho}+\|x\|_\gamma^{q(q+1)})\|A^\lambda h\|.
			\end{aligned}
		\end{align}
	\end{lm}
	
	\begin{proof}
		For $j=0,\ldots,n$, we have $\tilde\eta_0^{A^\lambda h}=0$ and
		\begin{align*}
			&\tilde\eta_{j+1}^{A^\lambda h}-\tilde\eta_j^{A^\lambda h}+\tau A\tilde\eta_{j+1}^{A^\lambda h}\\
			&=\tau P_NDF(X_{j+1})\tilde\eta_{j+1}^{A^\lambda h}+\tau P_NDF(X_{j+1})S_\tau^{j+1}A^\lambda h+P_NDG(X_j)\eta_j^{A^\lambda h}\Delta W_j.
		\end{align*}
		Testing the above equation by $2\tilde\eta_{j+1}^{A^\lambda h}$ and using the identity $2(a-b,a)=\|a\|^2-\|b\|^2+\|a-b\|^2$, we obtain
		\begin{align*}
			&\|\tilde\eta_{j+1}^{A^\lambda h}\|^2-\|\tilde\eta_j^{A^\lambda h}\|^2
			+\|\tilde\eta_{j+1}^{A^\lambda h}-\tilde\eta_j^{A^\lambda h}\|^2
			+2\tau\|\tilde\eta_{j+1}^{A^\lambda h}\|_1^2\\
			&=2\tau(P_NDF(X_{j+1})(\tilde\eta_{j+1}^{A^\lambda h}
			+S_\tau^{j+1}A^\lambda h),\tilde\eta_{j+1}^{A^\lambda h})+2(P_NDG(X_j)\eta_j^{A^\lambda h}\Delta W_j,
			\tilde\eta_{j+1}^{A^\lambda h}).
		\end{align*}
		Using the identity $a^2+ab=(a+b/2)^2-b^2/4$, the fact that $f'(X_{j+1})\le K_3^+$, (A1), and Young inequality, we have
		\begin{align*}
			&(P_NDF(X_{j+1})(\tilde\eta_{j+1}^{A^\lambda h}
			+S_\tau^{j+1}A^\lambda h),\tilde\eta_{j+1}^{A^\lambda h})\\
			&\le K_3^+\|\tilde\eta_{j+1}^{A^\lambda h}\|^2
			+K_3^+(S_\tau^{j+1}A^\lambda h,\tilde\eta_{j+1}^{A^\lambda h})+\frac14\int_{\mathcal O}(K_3^+-f'(X_{j+1}))
			|S_\tau^{j+1}A^\lambda h|^2\,dx\\
			&\le\frac{3K_3^+}{2}\|\tilde\eta_{j+1}^{A^\lambda h}\|^2
			+C(1+\|X_{j+1}\|_V^q)\|S_\tau^{j+1}A^\lambda h\|^2.
		\end{align*}
		Moreover, by Young inequality, we get
		\begin{align*}
			&2(P_NDG(X_j)\eta_j^{A^\lambda h}\Delta W_j,\tilde\eta_{j+1}^{A^\lambda h})\\
			&=2(P_NDG(X_j)\eta_j^{A^\lambda h}\Delta W_j,
			\tilde\eta_{j+1}^{A^\lambda h}-\tilde\eta_j^{A^\lambda h})+2(P_NDG(X_j)\eta_j^{A^\lambda h}\Delta W_j,\tilde\eta_j^{A^\lambda h})\\
			&\le\|P_NDG(X_j)\eta_j^{A^\lambda h}\Delta W_j\|^2
			+\|\tilde\eta_{j+1}^{A^\lambda h}-\tilde\eta_j^{A^\lambda h}\|^2+2(P_NDG(X_j)\eta_j^{A^\lambda h}\Delta W_j,\tilde\eta_j^{A^\lambda h}).
		\end{align*}
		Combining the above estimates, we obtain
		\begin{align}
			&(1-3K_3^+\tau)\|\tilde\eta_{j+1}^{A^\lambda h}\|^2
			-\|\tilde\eta_j^{A^\lambda h}\|^2\notag\\
			&\le C\tau(1+\|X_{j+1}\|_V^q)\|S_\tau^{j+1}A^\lambda h\|^2
			+\|P_NDG(X_j)\eta_j^{A^\lambda h}\Delta W_j\|^2\notag\\
			&\quad+2(P_NDG(X_j)\eta_j^{A^\lambda h}\Delta W_j,
			\tilde\eta_j^{A^\lambda h}).\label{energy-eta}
		\end{align}
		By \eqref{aux-step-size}, we have 
		$(1-3K_3^+\tau)^{-(n+1)} \le e^{12K_3^+T}$.
		Moreover, by (A2), we have
		\begin{equation*}
			\mathbb E[\|P_NDG(X_j)\eta_j^{A^\lambda h}\Delta W_j\|^p\mid\mathcal F_{t_j}]\le C\tau^{p/2}\|\eta_j^{A^\lambda h}\|^p.
		\end{equation*}
		Multiplying \eqref{energy-eta} by $(1-3K_3^+\tau)^j$, by BDG, Young, and discrete Gronwall inequalities, we obtain
		\begin{equation*}
			\Big\|\max_{0\le j\le n+1}\|\tilde\eta_j^{A^\lambda h}\|\Big\|_{L^p(\Omega)}\le C(L_1+L_2),
		\end{equation*}
		where 
		\begin{align*}
			L_1=\Big(\tau\sum_{j=0}^{n}(1+\|X_{j+1}\|_{L^{pq/2}(\Omega;V)}^q)\|S_\tau^{j+1}A^\lambda h\|^2\Big)^{1/2},\quad
			L_2=\Big(\tau\sum_{j=0}^{n}\|S_\tau^jA^\lambda h\|^2\Big)^{1/2}.
		\end{align*}
		
		By \eqref{est-Xn}, \eqref{est-stau}, and $\lambda<1/2$, we have
		\begin{align*}
			L_1&\le C(1+\|x\|_\gamma^{q(q+1)})^{1/2}\Big(\tau\sum_{j=0}^{n}t_{j+1}^{-2\lambda}\Big)^{1/2}\|h\|
			\le C(1+\|x\|_\gamma^{q(q+1)})^{1/2}t_{n+1}^{1/2-\lambda}\|h\|.
		\end{align*}
		Separating $j=0$ in $L_2$ and by \eqref{est-stau}, we obtain
		\begin{align*}
			L_2\le\tau^{1/2}\|A^\lambda h\|+\Big(\tau\sum_{j=1}^{n}\|S_\tau^jA^\lambda h\|^2\Big)^{1/2}
			\le\tau^{1/2}\|A^\lambda h\|+Ct_{n+1}^{1/2-\lambda}\|h\|.
		\end{align*}
		Combining the above estimates, we obtain
		\begin{align}\label{est-tilde-eta-refined}
			\Big\|\max_{0\le j\le n+1}\|\tilde\eta_j^{A^\lambda h}\|\Big\|_{L^p(\Omega)}
			\le C(1+\|x\|_\gamma^{q(q+1)/2})t_{n+1}^{1/2-\lambda}\|h\|+C\tau^{1/2}\|A^\lambda h\|.
		\end{align}
		Since $\eta_{n+1}^{A^\lambda h}=S_\tau^{n+1}A^\lambda h+\tilde\eta_{n+1}^{A^\lambda h}$, by \eqref{est-stau}, we obtain
		\begin{align}\label{est-eta-n-L2}
			\|\eta_{n+1}^{A^\lambda h}\|_{L^p(\Omega;H)}\le C(1+t_{n+1}^{-\lambda}+\|x\|_\gamma^{q(q+1)/2})\|h\|+C\tau^{1/2}\|A^\lambda h\|.
		\end{align}
		
		Now we turn to estimate $\eta_{n+1}^{A^\lambda h}$ in $L^p(\Omega;\dot H^{2\rho})$-norm. Note that
		\begin{align*}
			\eta_{n+1}^{A^\lambda h}& =  S_\tau^{n+1}A^\lambda h+\tau\sum_{j=1}^{n+1}S_\tau^{n+2-j}P_NDF(X_j)\eta_j^{A^\lambda h}+S_\tau^{n+1}P_NDG(P_Nx)A^\lambda h\Delta W_0\\
			& \quad +\sum_{j=1}^{n}S_\tau^{n+1-j}P_NDG(X_j)\eta_j^{A^\lambda h}\Delta W_j.
		\end{align*}
		By discrete BDG and H\"older inequalities, \eqref{est-fu}, (A2), \eqref{est-Xn}, and \eqref{est-eta-n-L2}, we obtain
		\begin{align*}
			&\ \|A^\rho\eta_{n+1}^{A^\lambda h}\|_{L^p(\Omega;H)}\\*
			&\le Ct_{n+1}^{-(\lambda+\rho)}\|h\|+C\tau^{1/2}t_{n+1}^{-\rho}\|A^\lambda h\|\\*
			&\quad +C(1+\|x\|_\gamma^{q(q+1)})\tau\sum_{j=1}^{n+1}t_{n+2-j}^{-\rho}
			[(1+t_j^{-\lambda}+\|x\|_\gamma^{\frac{q(q+1)}{2}})\|h\|+\tau^{1/2}\|A^\lambda h\|]\\*
			&\quad +C\Bigl(\tau\sum_{j=1}^{n}t_{n+1-j}^{-2\rho}
			[(1+t_j^{-\lambda}+\|x\|_\gamma^{\frac{q(q+1)}{2}})\|h\|+\tau^{1/2}\|A^\lambda h\|]^2\Bigr)^{1/2}\\
			&\le Ct_{n+1}^{-(\lambda+\rho)}\|h\| +C(1+\|x\|_\gamma^{q(q+1)})
			(t_{n+1}^{1-\lambda-\rho}+(1+\|x\|_\gamma^{\frac{q(q+1)}{2}})t_{n+1}^{1-\rho})\|h\|\\*
			&\quad +C(t_{n+1}^{1/2-\lambda-\rho}+(1+\|x\|_\gamma^{\frac{q(q+1)}{2}})t_{n+1}^{1/2-\rho})\|h\|\\*
			&\quad +C\tau^{1/2}(t_{n+1}^{-\rho}+(1+\|x\|_\gamma^{q(q+1)})t_{n+1}^{1-\rho}
			+t_{n+1}^{1/2-\rho})\|A^\lambda h\|\\
			&\le C(1+t_{n+1}^{-(\lambda+\rho)}+\|x\|_\gamma^{\frac{3q(q+1)}{2}})\|h\| +C\tau^{1/2}(1+t_{n+1}^{-\rho}+\|x\|_\gamma^{q(q+1)})\|A^\lambda h\|.
		\end{align*}
		Here, in the second inequality above, we used two elementary inequalities: \\ 
		$\tau\sum_{j=1}^{n+1}t_{n+2-j}^{-\rho}t_j^{-\lambda}
		\le Ct_{n+1}^{1-\lambda-\rho}$ and 
		$\tau\sum_{j=1}^{n}t_{n+1-j}^{-2\rho}t_j^{-2\lambda}
		\le Ct_{n+1}^{1-2\lambda-2\rho}$.
		Finally, the estimate for $2\le p<4$ follows from the monotonicity of the $L^p(\Omega)$-norm.  
	\end{proof}

	Next, we investigate a priori estimates for $DU^\tau(t_{n+1}, \cdot)$ and $D^2 U^\tau(t_{n+1}, \cdot)$.
	
	\begin{prop}
		Assume (A1)--(A3). For any $\phi \in \mathcal C_b^2(H; \mathbb R)$ and $\alpha \in [0,1)$, there exists $C$ such that for all $0 \le n \le K-1$ and $h \in H_N$,
		\begin{align}  \label{DUtau}
			|DU^\tau(t_{n+1},x) (A^{\alpha}h)|
			\le C(1+t_{n+1}^{-\alpha}+\|x\|_\gamma^{3q^2+2q})\|h\|+C\tau(1+\|x\|_\gamma^{3q^2+2q})\|A^\alpha h\|.
		\end{align}
	\end{prop}
	
	\begin{proof}		
		Let $\alpha \in [0,1)$, $h \in H_N$, and $0 \le n \le K-1$. Then we have
		\begin{align*} 
			& DU^\tau(t_{n+1},x) (A^{\alpha}h)\\ 
			& =  \mathbb{E}[D\phi(X_{n+1})\eta_{n+1}^{A^{\alpha}h}] = \mathbb{E}[D\phi(X_{n+1})S_{\tau}^{n+1}A^{\alpha}h] + \mathbb{E}[D\phi(X_{n+1})\tilde{\eta}_{n+1}^{A^{\alpha}h}]\\
			& =  \mathbb E[D\phi(X_{n+1})S_\tau^{n+1}A^\alpha h]+\tau\sum_{l=0}^{n}\mathbb E[D\phi(X_{n+1})\Pi_{n:l+1}R_lP_NDF(X_{l+1})S_\tau^{l+1}A^\alpha h]\\
			& \quad + \sum_{l=0}^{n}\mathbb E[D\phi(X_{n+1}) \Pi_{n:l+1}R_l P_NDG(X_l)S_\tau^lA^\alpha h\Delta W_l]. 
		\end{align*}
		By Malliavin duality formula \cite[Lemma 2.3]{ZhangZouZhangCao2026} and chain rule, we obtain
		\begin{align*}
			&\ \mathbb E[D\phi(X_{n+1})\Pi_{n:l+1}R_l P_NDG(X_l)S_\tau^lA^\alpha h\Delta W_l]\\
			& =  \mathbb E\sum_{j=1}^{ \infty} \int_{t_l}^{t_{l+1}}\mathcal D_s^{\sqrt{q_j}\,\varphi_j}[D\phi(X_{n+1})\Pi_{n:l+1}R_lP_NDG(X_l)S_\tau^lA^\alpha h\,\sqrt{q_j}\,\varphi_j]\,ds\\
			& =  \mathbb E\sum_{j=1}^{ \infty} \int_{t_l}^{t_{l+1}}D^2\phi(X_{n+1})(\mathcal D_s^{\sqrt{q_j}\,\varphi_j}X_{n+1},\Pi_{n:l+1}R_lP_NDG(X_l)S_\tau^lA^\alpha h\,\sqrt{q_j}\,\varphi_j)\,ds\\
			& \quad +\mathbb E\sum_{j=1}^{ \infty} \int_{t_l}^{t_{l+1}}D\phi(X_{n+1})\mathcal D_s^{\sqrt{q_j}\,\varphi_j}(\Pi_{n:l+1}R_lP_NDG(X_l)S_\tau^lA^\alpha h\,\sqrt{q_j}\,\varphi_j)\,ds.
		\end{align*}
		It follows that 
		\begin{align*}
			&\ (DU^\tau(t_{n+1},x),A^\alpha h)\\
			& =  \mathbb E[D\phi(X_{n+1})A^\alpha S_\tau^{n+1}h]+ \tau \sum_{l=0}^{n} \mathbb E[D\phi(X_{n+1}) \Pi_{n:l+1}R_lP_NDF(X_{l+1})S_\tau^{l+1}A^\alpha h]\\
			& \quad +\sum_{l=0}^{n}\mathbb E \int_{t_l}^{t_{l+1}}(D^2\phi(X_{n+1})\mathcal D_sX_{n+1},\Pi_{n:l+1}R_lP_NDG(X_l)S_\tau^lA^\alpha h)_{\mathcal L_2^0}\,ds\\
			& \quad +\sum_{l=0}^{n}\mathbb E \int_{t_l}^{t_{l+1}}D\phi(X_{n+1})\mathcal D_s(\Pi_{n:l+1}R_lP_NDG(X_l)S_\tau^lA^\alpha h)\,ds\\
			&=: \mathcal A_1+\mathcal A_2+\mathcal A_3+\mathcal A_4.
		\end{align*}
		
		From \eqref{est-stau}, we have 
		\begin{align*}
			|\mathcal{A}_1| \le Ct_{n+1}^{-\alpha}\|h\|.
		\end{align*}
		By \eqref{Pi-nl}, \eqref{est-Xn}, and the smoothing property of $S_\tau$, we obtain
		\begin{align*}
			|\mathcal A_2|
			&\le C(1+\|x\|_\gamma^{q(q+1)})t_{n+1}^{1-\alpha}\|h\|.
		\end{align*} 
		
		To estimate $\mathcal A_3$ and $\mathcal A_4$, set
		\begin{align*}
			B_l=P_NDG(X_l)S_\tau^lA^\alpha h,\quad
			Y_j^l=\Pi_{j-1:l+1}R_lB_l,\qquad j=l+1,\ldots,n+1.
		\end{align*}
		By \eqref{Pi-nl}, \eqref{est-Rn-}, and (A2), for any $p\ge4$ and $l+1\le j\le n+1$,
		\begin{align*}
			\|Y_j^l\|_{L^p(\Omega;\mathcal L_2^0)}\le C\|B_l\|_{L^p(\Omega;\mathcal L_2^0)}
			\le C\|S_\tau^lA^\alpha h\|.
		\end{align*}
		Applying H\"older inequality, \eqref{est-Malliavin-Xn-L2}, and \eqref{est-stau}, we obtain
		\begin{align*}
			|\mathcal A_3|
			&\le C\tau(1+\|x\|_1)\sum_{l=0}^{n}\|S_\tau^lA^\alpha h\|
			\le C(1+\|x\|_1)t_{n+1}^{1-\alpha}\|h\|
			+C\tau(1+\|x\|_1)\|A^\alpha h\|.
		\end{align*}
		
		For $\mathcal A_4$, since $B_l$ is $\mathcal F_{t_l}$-measurable, the product rule gives
		\begin{align*}
			|\mathcal A_4|&\le C\sum_{l=0}^{n}\int_{t_l}^{t_{l+1}}\|(\mathcal D_s\Pi_{n:l+1})(R_lB_l)\|_{L^4(\Omega;H)}\,ds\\
			&\quad+C\sum_{l=0}^{n}\int_{t_l}^{t_{l+1}}\|\Pi_{n:l+1}((\mathcal D_sR_l)B_l)\|_{L^4(\Omega;H)}\,ds.
		\end{align*}
		We apply \eqref{est-DPi-HS}, \eqref{Pi-nl}, and \eqref{est-DRn} to derive
		\begin{align*}
			|\mathcal A_4|&\le C(1+\|x\|_\gamma^{3q^2+2q})\sum_{l=0}^{n}\int_{t_l}^{t_{l+1}}
			\Big[(\tau\sum_{j=l+1}^{n}t_{j+1-l}^{-d/4})^{1/2}+t_{n+1-l}^{1/2} \Big] \|B_l\|_{L^{24}(\Omega;\mathcal L_2^0)}\,ds\\
			&\quad+C(1+\|x\|_\gamma^{2q^2+q})\tau^{1-d/8}\sum_{l=0}^{n}\int_{t_l}^{t_{l+1}}\|B_l\|_{L^{12}(\Omega;\mathcal L_2^0)}\,ds \\
			&\le C\tau(1+\|x\|_\gamma^{3q^2+2q})\sum_{l=0}^{n}\|S_\tau^lA^\alpha h\|+C\tau^{2-d/8}(1+\|x\|_\gamma^{2q^2+q})\sum_{l=0}^{n}\|S_\tau^lA^\alpha h\|\\
			&\le C\tau(1+\|x\|_\gamma^{3q^2+2q})\sum_{l=0}^{n}\|S_\tau^lA^\alpha h\|.
		\end{align*}
		Finally, separating $l=0$ and using \eqref{est-stau} and $\alpha<1$, we obtain
		\begin{align*}
			|\mathcal A_4|
			&\le C(1+\|x\|_\gamma^{3q^2+2q})t_{n+1}^{1-\alpha}\|h\|
			+C\tau(1+\|x\|_\gamma^{3q^2+2q})\|A^\alpha h\|.
		\end{align*}
		
		Combining the estimates for $\mathcal A_1$--$\mathcal A_4$, we conclude \eqref{DUtau}.
	\end{proof}
	
	Define an exponent 
	\begin{align*}
		q_0 = \begin{cases}
			5q^2+4q-1,\text{ as }d=1,2,\\
			3q^3+8q^2+4q-1,\text{ as }d=3.
		\end{cases}
	\end{align*}
	
	\begin{prop}\label{prop-D2Utau}
		Assume (A1)--(A3). For any $\phi \in \mathcal C_b^2(H; \mathbb R)$ and $\alpha_1,\alpha_2 \in [0,1/2)$, there exists $C$ such that for all $0\le n\le K-1$, $h,g\in H_N$,  
		\begin{align*}
			& |D^2U^\tau(t_{n+1},x)(A^{\alpha_1}h,A^{\alpha_2}g)| \\
			& \le  C(1+t_{n+1}^{-(\alpha_1+\alpha_2)}+\|x\|_\gamma^{q_0})\|h\|\|g\|
			+ C\tau(1+\|x\|_\gamma^{q_0})\|A^{\alpha_1}h\|\|A^{\alpha_2}g\| \\
			& \quad +C\tau^{1/2}(1+t_{n+1}^{-(\alpha_1+\alpha_2)}+\|x\|_\gamma^{q_0})(\|A^{\alpha_1}h\|\|g\|+\|h\|\|A^{\alpha_2}g\|).
		\end{align*}
	\end{prop}

	We prepare the proof of Proposition \ref{prop-D2Utau} with the following three lemmas. Lemma~\ref{lm4.2} gives an estimate for the propagation operators, while Lemmas~\ref{lm-D2Utau-drift} and \ref{lm-D2Utau-diffusion} estimate the drift and diffusion contributions to the second variation.
	
	\begin{lm}\label{lm4.2} 
		Assume (A1)--(A3). For any $\phi\in\mathcal C_b^2(H; \mathbb R)$, $\varrho\in[0,1)$, $0\le l\le n\le K-1$, and $\nu\in L^4(\Omega,\mathcal F_{t_{l+1}};H_N)$, there exists $C$ such that  
		\begin{align}\label{est-DUtau-Rn} 
			|\mathbb E[D\phi(X_{n+1})\Pi_{n:l+1}R_lA^\varrho\nu]| \le C\mathbb E[(1+t_{n+1-l}^{-\varrho}+\|X_{l+1}\|_\gamma^{3q^2+3q})\|\nu\|]. 
		\end{align}
	\end{lm}
	
	\begin{proof}
		For deterministic $x,y\in H_N$, the chain rule gives
		\begin{align*}
			DU^\tau(t_{n-l},x)y
			=\mathbb E[D\phi(X_{n-l}^x)\eta_{n-l}^y(x)],
			\quad \text{where } \eta_n^y(x)=DX_n^x (y).
		\end{align*}
		By the time-homogeneous Markov property, we have 
		\begin{align*}
			\mathbb E[\phi(X_{n+1})\mid \mathcal F_{t_{l+1}}]
			= \mathbb E[\phi(X_{n+1})\mid X_{l+1}]
			= \mathbb E \phi(X_{n-l}^z) |_{z=X_{l+1}}
			=U^\tau(t_{n-l},X_{l+1}).
		\end{align*}
		Next, we apply the same argument jointly to $D\phi(X_{n-l}^z)\eta_{n-l}^y(z)$. Given $\mathcal F_{t_{l+1}}$, the remaining $n-l$ steps start from $X_{l+1}$ and the prescribed direction, and use independent Wiener increments (as $\Delta W_{l+1},\ldots,\Delta W_n$ are independent of $\mathcal F_{t_{l+1}}$) with the same joint distribution as those in a new realization of the scheme. 
		Thus, for any $\tilde\nu\in L^4(\Omega,\mathcal F_{t_{l+1}};H_N)$,
		\begin{align*}
			\mathbb E[D\phi(X_{n+1})\Pi_{n:l+1}\tilde\nu\mid\mathcal F_{t_{l+1}}] = \mathbb E[D\phi(X_{n-l}^z)\eta_{n-l}^y(z)] |_{z=X_{l+1}}^{y=\tilde\nu}  =DU^\tau(t_{n-l},X_{l+1})\tilde\nu.
		\end{align*}
		By \eqref{est-Rn-}, $R_lA^{\varrho}\nu\in L^4(\Omega,\mathcal F_{t_{l+1}};H_N)$. Choosing $\tilde\nu=R_lA^{\varrho}\nu$ and taking expectations implies
		\begin{align}\label{DUtau-Markov}
			\mathbb E[D\phi(X_{n+1})\Pi_{n:l+1}R_lA^{\varrho}\nu]
			=\mathbb E[DU^\tau(t_{n-l},X_{l+1})R_lA^{\varrho}\nu].
		\end{align}
		
		By the definitions of $R_l$ and $S_\tau$, we have $R_l-S_\tau=\tau R_lP_NDF(X_{l+1})S_\tau$. Since $A^\varrho$ commutes with $S_\tau$, we obtain
		\begin{align*}
			R_lA^\varrho\nu
			=A^\varrho S_\tau\nu+\tau R_lP_NDF(X_{l+1})A^\varrho S_\tau\nu.
		\end{align*}
		For $0\le l<n$, the above resolvent identity and \eqref{DUtau} give
		\begin{align*}
			&\mathbb E|DU^\tau(t_{n-l},X_{l+1})R_lA^\varrho\nu|\\
			&\le \mathbb E|DU^\tau(t_{n-l},X_{l+1})A^\varrho S_\tau\nu|
			+C\tau \mathbb E|DU^\tau(t_{n-l},X_{l+1}) R_lP_NDF(X_{l+1})A^\varrho S_\tau\nu|.
		\end{align*}
		Applying \eqref{emb}, \eqref{est-Rn}, \eqref{est-stau}, and \eqref{DUtau} with direction $S_\tau\nu$ and $\alpha=\varrho$ and with direction $R_lP_NDF(X_{l+1})A^\varrho S_\tau\nu$ and $\alpha=0$, we obtain
		\begin{align*}
			&\mathbb E|DU^\tau(t_{n-l},X_{l+1})R_lA^\varrho\nu|\\
			&\le C\mathbb E[(1+t_{n-l}^{-\varrho}+\|X_{l+1}\|_\gamma^{3q^2+2q})\|S_\tau\nu\|]
			+C\tau\mathbb E[(1+\|X_{l+1}\|_\gamma^{3q^2+2q})\|A^\varrho S_\tau\nu\|]\\
			& \quad +C\tau\mathbb E[(1+\|X_{l+1}\|_\gamma^{3q^2+2q}) (1+\|X_{l+1}\|_\gamma^q) \|A^\varrho S_\tau\nu\|]\\ 
			& \le C\mathbb E[(1+t_{n+1-l}^{-\varrho}+\|X_{l+1}\|_\gamma^{3q^2+3q})\|\nu\|].
		\end{align*}
		For $l=n$, the same resolvent identity, the boundedness of $D\phi$, and \eqref{est-stau} yield
		\begin{align*}
			\mathbb E|D\phi(X_{n+1})R_nA^\varrho\nu|
			&\le C\mathbb E[(1+t_1^{-\varrho}+\|X_{n+1}\|_\gamma^{3q^2+3q})\|\nu\|].
		\end{align*}
		The two estimates above and \eqref{DUtau-Markov} imply \eqref{est-DUtau-Rn}.
	\end{proof}

	\begin{lm}\label{lm-D2Utau-drift}
		Assume (A1)--(A3). Let $\phi\in\mathcal C_b^2(H; \mathbb R)$, $\alpha_1,\alpha_2\in[0,1/2)$, and $h,g\in H_N$. For $0\le n\le K-1$, set
		\begin{align*}
			\mathcal G_1:=\tau\sum_{l=0}^{n}\mathbb E[D\phi(X_{n+1})\Pi_{n:l+1}R_lP_ND^2F(X_{l+1})(\eta_{l+1}^{A^{\alpha_1}h},\eta_{l+1}^{A^{\alpha_2}g})].
		\end{align*}
		Then there exists $C$ such that
		\begin{align*}
			|\mathcal G_1|&\le C(1+t_{n+1}^{-(\alpha_1+\alpha_2)}+\|x\|_\gamma^{q_0})\|h\|\|g\| +C\tau(1+\|x\|_\gamma^{q_0})\|A^{\alpha_1}h\|\|A^{\alpha_2}g\| \\
			&\quad+C\tau^{1/2}(1+t_{n+1}^{-(\alpha_1+\alpha_2)}+\|x\|_\gamma^{q_0})
			(\|A^{\alpha_1}h\|\|g\|+\|h\|\|A^{\alpha_2}g\|).
		\end{align*}
	\end{lm}
	
	\begin{proof}
		We first consider the cases $d=1$ and $d=2$.
		When $d=1$, take
		$\varrho=3/8$ and $\mu_1=\mu_2=0$.
		When $d=2$, for any $0<\varepsilon<\min\{\frac{1-\alpha_1-\alpha_2}{4},\frac1{40}\}$,  take
		$\varrho=1/2-\varepsilon$ and $\mu_1=\mu_2=2\varepsilon$.
		These choices ensure that
		\begin{align*}
			\mu_1+\mu_2+2\varrho>\frac d2,\qquad
			\alpha_1+\alpha_2+\frac{\mu_1+\mu_2}{2}<1.
		\end{align*}
		By the boundedness of $D\phi$, we have
		\begin{align*}
			|\mathcal G_1|&\le \tau|\phi|_{\mathcal C_b^1(H)}\sum_{l=0}^{n}\mathbb E\|\Pi_{n:l+1}R_lP_ND^2F(X_{l+1})(\eta_{l+1}^{A^{\alpha_1}h},\eta_{l+1}^{A^{\alpha_2}g})\|\\
			&\le C\tau\sum_{l=0}^{n}\|\Pi_{n:l+1}R_lA^\varrho A^{-\varrho}P_ND^2F(X_{l+1})(\eta_{l+1}^{A^{\alpha_1}h},\eta_{l+1}^{A^{\alpha_2}g})\|_{L^4(\Omega;H)}.
		\end{align*}
		Applying the estimate \eqref{lm-Pi-Rn} with $p=4$, we obtain
		\begin{align*}
			|\mathcal G_1|\le C(1+\|x\|_\gamma^{q(q+1)})\tau\sum_{l=0}^{n}t_{n+1-l}^{-\varrho}
			\|P_ND^2F(X_{l+1})(\eta_{l+1}^{A^{\alpha_1}h},\eta_{l+1}^{A^{\alpha_2}g})\|_{L^8(\Omega;\dot H^{-2\varrho})}.
		\end{align*}
		By \eqref{est-D^2F} and H\"older inequality,
		\begin{align*}
			&\ \|P_ND^2F(X_{l+1})(\eta_{l+1}^{A^{\alpha_1}h},\eta_{l+1}^{A^{\alpha_2}g})\|_{L^8(\Omega;\dot H^{-2\varrho})}\\
			&\le C(1+\|X_{l+1}\|_{L^{24(q-1)}(\Omega;V)}^{q-1})
			\|\eta_{l+1}^{A^{\alpha_1}h}\|_{L^{24}(\Omega;\dot H^{\mu_1})}\|\eta_{l+1}^{A^{\alpha_2}g}\|_{L^{24}(\Omega;\dot H^{\mu_2})}.
		\end{align*}
		Then, \eqref{est-Xn} yields
		\begin{align*}
			|\mathcal G_1|\le C(1+\|x\|_\gamma^{2q^2+q-1})\tau\sum_{l=0}^{n}t_{n+1-l}^{-\varrho}
			\|\eta_{l+1}^{A^{\alpha_1}h}\|_{L^{24}(\Omega;\dot H^{\mu_1})}\|\eta_{l+1}^{A^{\alpha_2}g}\|_{L^{24}(\Omega;\dot H^{\mu_2})}.
		\end{align*} 
		
		For $i=1,2$ and $t>0$, set
		$a_i(t)=t^{-\alpha_i-\mu_i/2}+1+\|x\|_\gamma^{3q(q+1)/2}$ and $b_i(t)=t^{-\mu_i/2}+1+\|x\|_\gamma^{q(q+1)}$.
		By Lemma \ref{lm-est-eta-n}, we get
		\begin{align*}
			\|\eta_{l+1}^{A^{\alpha_1}h}\|_{L^{24}(\Omega;\dot H^{\mu_1})}
			&\le Ca_1(t_{l+1})\|h\|+C\tau^{1/2}b_1(t_{l+1})\|A^{\alpha_1}h\|,\\
			\|\eta_{l+1}^{A^{\alpha_2}g}\|_{L^{24}(\Omega;\dot H^{\mu_2})}
			&\le Ca_2(t_{l+1})\|g\|+C\tau^{1/2}b_2(t_{l+1})\|A^{\alpha_2}g\|.
		\end{align*}
		Substituting these bounds and separating the four products, we obtain
		\begin{align*}
			|\mathcal G_1|&\le \mathcal G_{11}\|h\|\|g\|+\mathcal G_{12}\|h\|\|A^{\alpha_2}g\|
			+\mathcal G_{13}\|A^{\alpha_1}h\|\|g\|+\mathcal G_{14}\|A^{\alpha_1}h\|\|A^{\alpha_2}g\|,
		\end{align*}
		where 
		\begin{align*}
			\mathcal G_{11}&=C(1+\|x\|_\gamma^{2q^2+q-1})\tau\sum_{l=0}^{n}t_{n+1-l}^{-\varrho}a_1(t_{l+1})a_2(t_{l+1}),\\
			\mathcal G_{12}&=C(1+\|x\|_\gamma^{2q^2+q-1})\tau^{3/2}\sum_{l=0}^{n}t_{n+1-l}^{-\varrho}a_1(t_{l+1})b_2(t_{l+1}),\\
			\mathcal G_{13}&=C(1+\|x\|_\gamma^{2q^2+q-1})\tau^{3/2}\sum_{l=0}^{n}t_{n+1-l}^{-\varrho}b_1(t_{l+1})a_2(t_{l+1}),\\
			\mathcal G_{14}&=C(1+\|x\|_\gamma^{2q^2+q-1})\tau^2\sum_{l=0}^{n}t_{n+1-l}^{-\varrho}b_1(t_{l+1})b_2(t_{l+1}).
		\end{align*}
		Note that the choices of $\varrho,\mu_1,\mu_2$ imply
		\begin{align*}
			&1-\varrho-(\alpha_1+\alpha_2)-\frac{\mu_1+\mu_2}{2}
			>-\frac{3q(q+1)(\alpha_1+\alpha_2)}{5q^2+4q-1},\\
			&1-\varrho-\alpha_i-\frac{\mu_i}{2}
			\ge-\frac{3q(q+1)(\alpha_1+\alpha_2)}{2(5q^2+4q-1)},\quad i=1,2.
		\end{align*}
		The discrete convolution estimate
		$\tau\sum_{l=0}^{n}t_{n+1-l}^{-\varrho}t_{l+1}^{-\beta}
		\le Ct_{n+1}^{1-\varrho-\beta}$, $0\le\beta<1$, 
		yields
		\begin{align*}
			\mathcal G_{11}&\le C(1+\|x\|_\gamma^{2q^2+q-1})t_{n+1}^{1-\varrho-(\alpha_1+\alpha_2)-(\mu_1+\mu_2)/2} +C(1+\|x\|_\gamma^{5q^2+4q-1})t_{n+1}^{1-\varrho} \\
			&\quad+C(1+\|x\|_\gamma^{(7q^2+5q-2)/2})
			(t_{n+1}^{1-\varrho-\alpha_1-\mu_1/2}+t_{n+1}^{1-\varrho-\alpha_2-\mu_2/2}).
		\end{align*}
		To apply Young inequality, set
		$M_x=1+\|x\|_\gamma^{5q^2+4q-1}$ and 
		$\theta=(2q^2+q-1)(5q^2+4q-1)^{-1} \in (0,1)$.
		Using the preceding bounds on the time exponents, we have
		\begin{align*}
			\mathcal G_{11}&\le C(1+\|x\|_\gamma^{2q^2+q-1})t_{n+1}^{-(1-\theta)(\alpha_1+\alpha_2)}\\
			&\quad+C(1+\|x\|_\gamma^{(7q^2+5q-2)/2})t_{n+1}^{-(1-\theta)(\alpha_1+\alpha_2)/2}+CM_x\\
			&\le CM_x^\theta(t_{n+1}^{-(\alpha_1+\alpha_2)})^{1-\theta}
			+CM_x^{(1+\theta)/2}(t_{n+1}^{-(\alpha_1+\alpha_2)})^{(1-\theta)/2}+CM_x.
		\end{align*}
		By Young inequality, we get
		\begin{align*}
			M_x^\theta(t_{n+1}^{-(\alpha_1+\alpha_2)})^{1-\theta}
			&\le\theta M_x+(1-\theta)t_{n+1}^{-(\alpha_1+\alpha_2)},\\
			M_x^{(1+\theta)/2}(t_{n+1}^{-(\alpha_1+\alpha_2)})^{(1-\theta)/2}
			&\le\frac{1+\theta}{2}M_x+\frac{1-\theta}{2}t_{n+1}^{-(\alpha_1+\alpha_2)}.
		\end{align*}
		Consequently,
		\begin{align*}
			\mathcal G_{11}\le C(M_x+t_{n+1}^{-(\alpha_1+\alpha_2)})
			=C(1+t_{n+1}^{-(\alpha_1+\alpha_2)}+\|x\|_\gamma^{5q^2+4q-1}).
		\end{align*}
		Similarly, we obtain
		\begin{align*}
			\mathcal G_{1j}&\le C\tau^{1/2}(1+t_{n+1}^{-(\alpha_1+\alpha_2)}+\|x\|_\gamma^{5q^2+4q-1}), ~ j=2,3;  \quad 
			\mathcal G_{14} \le C\tau(1+\|x\|_\gamma^{5q^2+4q-1}).
		\end{align*}
		Combining the estimates for $\mathcal G_{11},\ldots,\mathcal G_{14}$ proves the assertion for $d=1,2$.
		
		Next we estimate $\mathcal G_1$ when $d=3$. Take $\varrho=4/5$ and recall that $q_0=3q^3+8q^2+4q-1$ in this case.
		Set
		$\Psi_{l+1}=P_ND^2F(X_{l+1})(\eta_{l+1}^{A^{\alpha_1}h},\eta_{l+1}^{A^{\alpha_2}g})$.
		By H\"older inequality, and Lemmas \ref{lm-est-Xn} and \ref{lm-est-eta-n}, we have $A^{-\varrho}\Psi_{l+1}\in L^4(\Omega,\mathcal F_{t_{l+1}};H_N)$. Applying \eqref{DUtau-Markov} and \eqref{est-DUtau-Rn} with $\nu=A^{-\varrho}\Psi_{l+1}$, we obtain
		\begin{align*}
			|\mathcal G_1|&=\Big|\tau\sum_{l=0}^{n}\mathbb E[DU^\tau(t_{n-l},X_{l+1})R_l\Psi_{l+1}]\Big|\\
			&\le C\tau\sum_{l=0}^{n}\mathbb E[(1+t_{n+1-l}^{-4/5}+\|X_{l+1}\|_\gamma^{3q^2+3q})\|\Psi_{l+1}\|_{-2\varrho}].
		\end{align*}
		By \eqref{est-D^2F}, \eqref{est-Xn}, and H\"older inequality, we have
		\begin{align*}
			|\mathcal G_1|&\le C\tau\sum_{l=0}^{n}\mathbb E[(1+t_{n+1-l}^{-4/5}+\|X_{l+1}\|_\gamma^{3q^2+3q})
			(1+\|X_{l+1}\|_V^{q-1})\|\eta_{l+1}^{A^{\alpha_1}h}\|\|\eta_{l+1}^{A^{\alpha_2}g}\|]\\
			&\le C\tau\sum_{l=0}^{n}k_l\|\eta_{l+1}^{A^{\alpha_1}h}\|_{L^4(\Omega;H)}\|\eta_{l+1}^{A^{\alpha_2}g}\|_{L^4(\Omega;H)},
		\end{align*}
		where
		$k_l=(1+\|x\|_\gamma^{q^2-1})t_{n+1-l}^{-4/5}+1+\|x\|_\gamma^{3q^3+7q^2+3q-1}$.
		
		For $i=1,2$, let $c_i(t)=t^{-\alpha_i}+1+\|x\|_\gamma^{q(q+1)/2}$. By \eqref{est-eta-n-L2}, we have
		\begin{align*}
			\|\eta_{l+1}^{A^{\alpha_1}h}\|_{L^4(\Omega;H)}&\le Cc_1(t_{l+1})\|h\|+C\tau^{1/2}\|A^{\alpha_1}h\|,\\
			\|\eta_{l+1}^{A^{\alpha_2}g}\|_{L^4(\Omega;H)}&\le Cc_2(t_{l+1})\|g\|+C\tau^{1/2}\|A^{\alpha_2}g\|.
		\end{align*}
		Substituting these bounds and separating the four products, we obtain
		\begin{align*}
			|\mathcal G_1|\le\tilde{\mathcal G}_{11}\|h\|\|g\|+\tilde{\mathcal G}_{12}\|h\|\|A^{\alpha_2}g\|+\tilde{\mathcal G}_{13}\|A^{\alpha_1}h\|\|g\|+\tilde{\mathcal G}_{14}\|A^{\alpha_1}h\|\|A^{\alpha_2}g\|,
		\end{align*}
		where
		\begin{align*}
			\tilde{\mathcal G}_{11}&=C\tau\sum_{l=0}^{n}k_lc_1(t_{l+1})c_2(t_{l+1}),&
			\tilde{\mathcal G}_{12}&=C\tau^{3/2}\sum_{l=0}^{n}k_lc_1(t_{l+1}),\\
			\tilde{\mathcal G}_{13}&=C\tau^{3/2}\sum_{l=0}^{n}k_lc_2(t_{l+1}),&
			\tilde{\mathcal G}_{14}&=C\tau^2\sum_{l=0}^{n}k_l.
		\end{align*}
		
		Set $\sigma=\alpha_1+\alpha_2<1$. For $\varrho=4/5$ and any $\beta\in[0,1)$, we have
		\begin{align*}
			\tau\sum_{l=0}^{n}t_{n+1-l}^{-4/5}t_{l+1}^{-\beta}
			\le Ct_{n+1}^{1/5-\beta},\quad \tau\sum_{l=0}^{n}t_{l+1}^{-\beta}
			\le Ct_{n+1}^{1-\beta}.
		\end{align*}
		Applying the above discrete convolution estimate to the terms containing $t_{l+1}^{-\sigma}$, $t_{l+1}^{-\alpha_1}$, $t_{l+1}^{-\alpha_2}$, and $1$, respectively, we obtain
		\begin{align*}
			\tilde{\mathcal G}_{11}&\le C(1+\|x\|_\gamma^{q^2-1})t_{n+1}^{1/5-\sigma}
			+C(1+\|x\|_\gamma^{q_0}) \\
			&\quad+C(1+\|x\|_\gamma^{(3q^2+q-2)/2})(t_{n+1}^{1/5-\alpha_1}+t_{n+1}^{1/5-\alpha_2}) \\
			& \le C(1+t_{n+1}^{-\sigma}+\|x\|_\gamma^{q_0}).
		\end{align*} 
		Here the last inequality follows from Young inequality with conjugate exponents $(5,5/4)$ and $(5/2,5/3)$, respectively, and the facts that
		\begin{align*}
			t_{n+1}^{1/5-\sigma}\le C_T(t_{n+1}^{-\sigma})^{4/5},\quad
			t_{n+1}^{1/5-\alpha_i}\le C_T(t_{n+1}^{-\sigma})^{3/5},\qquad i=1,2,
		\end{align*}
		and $\max\{5(q^2-1),5(3q^2+q-2)/4\}\le q_0$ for $q\ge2$.
		Applying the same time-power comparisons and Young inequality to $\tilde{\mathcal G}_{12}$ and $\tilde{\mathcal G}_{13}$, we obtain
		\begin{align*}
			\tilde{\mathcal G}_{1j}\le C\tau^{1/2}(1+t_{n+1}^{-\sigma}+\|x\|_\gamma^{q_0}),\qquad j=2,3.
		\end{align*}
		For $\tilde{\mathcal G}_{14}$, its definition and the summation estimates give
		\begin{align*}
			\tilde{\mathcal G}_{14}
			\le C\tau[(1+\|x\|_\gamma^{q^2-1})t_{n+1}^{1/5}
			+(1+\|x\|_\gamma^{3q^3+7q^2+3q-1})t_{n+1}] \le C\tau(1+\|x\|_\gamma^{q_0}).
		\end{align*}
		These bounds prove the assertion for $d=3$ and complete the proof.
	\end{proof}

	\begin{lm}\label{lm-D2Utau-diffusion}
		Assume (A1)--(A3). Let $\phi\in\mathcal C_b^2(H; \mathbb R)$, $\alpha_1,\alpha_2\in[0,1/2)$, $h,g\in H_N$. Set $B_l:=P_ND^2G(X_l)(\eta_l^{A^{\alpha_1}h},\eta_l^{A^{\alpha_2}g})$, $0\le l\le K-1$, and 
		\begin{align*}
			\mathcal B:=\sum_{l=0}^{n}\mathbb E[D\phi(X_{n+1})\Pi_{n:l+1}R_l B_l \Delta W_l], \quad 0\le n\le K-1.
		\end{align*} 
		Then there exists $C$ such that
		\begin{align*}
			|\mathcal B|&\le C(1+\|x\|_\gamma^{5q^2+4q-1})\|h\|\|g\|+C\tau(1+\|x\|_\gamma^{5q^2+4q-1})\|A^{\alpha_1}h\|\|A^{\alpha_2}g\|\\
			&\quad+C\tau^{1/2}(1+\|x\|_\gamma^{5q^2+4q-1})
			(\|A^{\alpha_1}h\|\|g\|+\|h\|\|A^{\alpha_2}g\|).
		\end{align*}
	\end{lm}
	
	\begin{proof}
		Since $B_l$ is $\mathcal F_{t_l}$-measurable, the Malliavin duality formula gives
		\begin{align*}
			\mathcal B&=\sum_{l=0}^{n}\mathbb E\int_{t_l}^{t_{l+1}}
			\Big(D^2\phi(X_{n+1})\mathcal D_sX_{n+1},\Pi_{n:l+1}R_lB_l\Big)_{\mathcal L_2^0}\,ds\\
			&\quad+\sum_{l=0}^{n}\mathbb E\int_{t_l}^{t_{l+1}}
			D\phi(X_{n+1})\mathcal D_s(\Pi_{n:l+1}R_lB_l)\,ds
			=:\mathcal G_2+\mathcal G_3.
		\end{align*}
		By \eqref{est-eta-n-L2}, for any $p\ge2$, $\lambda\in[0,1/2)$, $h\in H_N$, and $1\le l\le K$, we have
		\begin{align*}
			\|\eta_l^{A^\lambda h}\|_{L^p(\Omega;H)}
			\le C(t_l^{-\lambda}+1+\|x\|_\gamma^{q(q+1)/2})\|h\|+C\tau^{1/2}\|A^\lambda h\|.
		\end{align*}
		For $i=1,2$ and $t>0$, let $c_i(t)=t^{-\alpha_i}+1+\|x\|_\gamma^{q(q+1)/2}$, and set
		\begin{align*}
			J_{n,p}:=\tau\sum_{l=0}^{n}\|\eta_l^{A^{\alpha_1}h}\|_{L^p(\Omega;H)}\|\eta_l^{A^{\alpha_2}g}\|_{L^p(\Omega;H)}.
		\end{align*}
		Since $\alpha_1+\alpha_2<1$ and $t_{n+1}\le T$, the summation estimate $\tau\sum_{l=1}^{n}t_l^{-\beta}\le Ct_{n+1}^{1-\beta}$ for $0\le\beta<1$ gives
		\begin{align*}
			& \tau\sum_{l=1}^{n}c_1(t_l)c_2(t_l) \\
			&\le C[t_{n+1}^{1-\alpha_1-\alpha_2}
			+(1+\|x\|_\gamma^{q(q+1)/2})(t_{n+1}^{1-\alpha_1}+t_{n+1}^{1-\alpha_2})+(1+\|x\|_\gamma^{q(q+1)})t_{n+1}]\\
			&\le C(1+\|x\|_\gamma^{q(q+1)}).
		\end{align*}
		Note that
		\begin{align*}
			\tau\sum_{l=1}^{n}c_i(t_l)
			\le C[t_{n+1}^{1-\alpha_i}+(1+\|x\|_\gamma^{q(q+1)/2})t_{n+1}]
			\le C(1+\|x\|_\gamma^{q(q+1)/2}),\quad i=1,2.
		\end{align*}
		Separating $l=0$, using $\eta_0^{A^{\alpha_1}h}=A^{\alpha_1}h$ and $\eta_0^{A^{\alpha_2}g}=A^{\alpha_2}g$, and substituting the preceding bounds, we obtain
		\begin{align}
				J_{n,p}&\le C(1+\|x\|_\gamma^{q(q+1)})\|h\|\|g\|
				+C\tau\|A^{\alpha_1}h\|\|A^{\alpha_2}g\| \notag \\
				&\quad+C\tau^{1/2}(1+\|x\|_\gamma^{q(q+1)/2})
				(\|A^{\alpha_1}h\|\|g\|+\|h\|\|A^{\alpha_2}g\|). \label{est-eta-product-sum} 
		\end{align}
		
		We first investigate $\mathcal{G}_2$. By (A2) and H\"older inequality, we get
		\begin{align}\label{est-D2G-eta-product}
			\|B_l\|_{L^r(\Omega;\mathcal L_2^0)}
			\le C\|\eta_l^{A^{\alpha_1}h}\|_{L^{2r}(\Omega;H)}\|\eta_l^{A^{\alpha_2}g}\|_{L^{2r}(\Omega;H)},\qquad r\ge1.
		\end{align}
		By H\"older inequality, \eqref{Pi-nl}, and \eqref{est-Malliavin-Xn-L2}, we have
		\begin{align*}
			|\mathcal G_2|&\le C\sum_{l=0}^{n}\int_{t_l}^{t_{l+1}}
			\|\mathcal D_sX_{n+1}\|_{L^4(\Omega;\mathcal L_2^0)}
			\|\Pi_{n:l+1}R_lB_l\|_{L^4(\Omega;\mathcal L_2^0)}\,ds\\
			&\le C\tau(1+\|x\|_1)\sum_{l=0}^{n}\|B_l\|_{L^4(\Omega;\mathcal L_2^0)}.
		\end{align*}
		Applying \eqref{est-D2G-eta-product} with $r=4$, and then \eqref{est-eta-product-sum} with $p=8$, we obtain
		\begin{align*}
			|\mathcal G_2|&\le C(1+\|x\|_1)J_{n,8}\\
			&\le C(1+\|x\|_\gamma^{q(q+1)+1})\|h\|\|g\|
			+C\tau(1+\|x\|_1)\|A^{\alpha_1}h\|\|A^{\alpha_2}g\| \\
			&\quad+C\tau^{1/2}(1+\|x\|_\gamma^{q(q+1)/2+1})
			(\|A^{\alpha_1}h\|\|g\|+\|h\|\|A^{\alpha_2}g\|).
		\end{align*}
		
		Next, we estimate $\mathcal G_3$. Since $B_l$ is $\mathcal F_{t_l}$-measurable, $\mathcal D_sB_l=0$ for a.e. $s\in(t_l,t_{l+1})$. The product rule gives
		\begin{align*}
			|\mathcal G_3|&\le C\sum_{l=0}^{n}\int_{t_l}^{t_{l+1}}
			\|(\mathcal D_s\Pi_{n:l+1})(R_lB_l)\|_{L^4(\Omega;H)}\,ds\\
			&\quad+C\sum_{l=0}^{n}\int_{t_l}^{t_{l+1}}
			\|\Pi_{n:l+1}((\mathcal D_sR_l)B_l)\|_{L^4(\Omega;H)}\,ds.
		\end{align*}
		For the first term, we obtain directly from \eqref{est-DPi-HS} that
		\begin{align*}
			&\|(\mathcal D_s\Pi_{n:l+1})(R_lB_l)\|_{L^4(\Omega;H)}\\
			&\le C(1+\|x\|_\gamma^{3q^2+2q})
			[(\tau\sum_{j=l+1}^{n}t_{j+1-l}^{-d/4})^{1/2}+t_{n+1-l}^{1/2}]
			\|B_l\|_{L^{24}(\Omega;\mathcal L_2^0)}.
		\end{align*}
		For the second term, differentiating the defining equation for $R_l$ gives
		\begin{align*}
			(\mathcal D_s^uR_l)v=\tau R_lP_ND^2F(X_{l+1})(\mathcal D_s^uX_{l+1},R_lv),\qquad u\in U_0,\quad v\in H_N.
		\end{align*}
		By (A1), \eqref{est-Rn}, \eqref{est-Rn-}, and Cauchy--Schwarz inequality,
		\begin{align*}
			\|(\mathcal D_sR_l)B_l\|
			\le C\tau^{1-d/8}(1+\|X_{l+1}\|_V^{q-1})
			\|\mathcal D_sX_{l+1}\|_{\mathcal L_2^{d/4}}\|B_l\|_{\mathcal L_2^0}.
		\end{align*}
		Applying H\"older inequality, \eqref{est-Xn}, and \eqref{est-Malliavin-Xn-alpha}, we obtain
		\begin{align*}
			& \|(\mathcal D_sR_l)B_l\|_{L^4(\Omega;H)} \\
			&\le C\tau^{1-d/8}(1+\|X_{l+1}\|_{L^{12(q-1)}(\Omega;V)}^{q-1}) \|\mathcal D_sX_{l+1}\|_{L^{12}(\Omega;\mathcal L_2^{d/4})}
			\|B_l\|_{L^{12}(\Omega;\mathcal L_2^0)}\\
			&\le C(1+\|x\|_\gamma^{2q^2+q})\tau^{1-d/8}\|B_l\|_{L^{12}(\Omega;\mathcal L_2^0)}.
		\end{align*}
		Since $(\mathcal D_sR_l)B_l$ is $\mathcal F_{t_{l+1}}$-measurable, \eqref{Pi-nl} yields
		\begin{align*}
			\|\Pi_{n:l+1}((\mathcal D_sR_l)B_l)\|_{L^4(\Omega;H)}
			&\le C\|(\mathcal D_sR_l)B_l\|_{L^4(\Omega;H)}\\
			&\le C(1+\|x\|_\gamma^{2q^2+q})\tau^{1-d/8}\|B_l\|_{L^{12}(\Omega;\mathcal L_2^0)}.
		\end{align*} 
		Integrating over $(t_l,t_{l+1})$ and applying \eqref{est-D2G-eta-product} with $r=24$, we obtain
		\begin{align*}
			|\mathcal G_3|\le C\tau(1+\|x\|_\gamma^{3q^2+2q})\sum_{l=0}^{n}\|B_l\|_{L^{24}(\Omega;\mathcal L_2^0)}
			\le C(1+\|x\|_\gamma^{3q^2+2q})J_{n,48}.
		\end{align*}
		By \eqref{est-eta-product-sum} with $p=48$, we get
		\begin{align*}
			|\mathcal G_3|&\le C(1+\|x\|_\gamma^{4q^2+3q})\|h\|\|g\| +C\tau(1+\|x\|_\gamma^{3q^2+2q})\|A^{\alpha_1}h\|\|A^{\alpha_2}g\| \\
			&\quad+C\tau^{1/2}(1+\|x\|_\gamma^{(7q^2+5q)/2})
			(\|A^{\alpha_1}h\|\|g\|+\|h\|\|A^{\alpha_2}g\|).
		\end{align*} 
		
		Therefore, we obtain
		\begin{align*}
			|\mathcal B| & \le|\mathcal G_2|+|\mathcal G_3| \\
			&\le C(1+\|x\|_\gamma^{5q^2+4q-1})\|h\|\|g\| +C\tau(1+\|x\|_\gamma^{5q^2+4q-1})\|A^{\alpha_1}h\|\|A^{\alpha_2}g\| \\
			&\quad+C\tau^{1/2}(1+\|x\|_\gamma^{5q^2+4q-1})
			(\|A^{\alpha_1}h\|\|g\|+\|h\|\|A^{\alpha_2}g\|).
		\end{align*}
		This proves the assertion.
	\end{proof}
	
	Now we are in a position to prove Proposition \ref{prop-D2Utau}.
	
	\begin{proof}[Proof of Proposition \ref{prop-D2Utau}] 
		For any $h,g \in H_N$, define $\zeta_{n+1}^{A^{\alpha_1}h,A^{\alpha_2}g}=D^2X_{n+1}(A^{\alpha_1}h,A^{\alpha_2}g)$. Then $\zeta_0^{A^{\alpha_1}h,A^{\alpha_2}g}=0$ and
		\begin{align*}
			\zeta_{n+1}^{A^{\alpha_1}h,A^{\alpha_2}g}& =  \Pi_n\zeta_n^{A^{\alpha_1}h,A^{\alpha_2}g}+\tau R_nP_ND^2F(X_{n+1})(\eta_{n+1}^{A^{\alpha_1}h},\eta_{n+1}^{A^{\alpha_2}g})\\
			& \quad +R_nP_ND^2G(X_n)(\eta_n^{A^{\alpha_1}h},\eta_n^{A^{\alpha_2}g})\Delta W_n.
		\end{align*}
		Iterating this identity yields
		\begin{align}\label{zeta-n-sum}
			\begin{aligned}
				\zeta_{n+1}^{A^{\alpha_1}h,A^{\alpha_2}g}& =  \tau\sum_{l=0}^{n}\Pi_{n:l+1}R_lP_ND^2F(X_{l+1})(\eta_{l+1}^{A^{\alpha_1}h},\eta_{l+1}^{A^{\alpha_2}g})\\
				& \quad +\sum_{l=0}^{n}\Pi_{n:l+1}R_l\Big( \int_{t_l}^{t_{l+1}}P_ND^2G(X_l)(\eta_l^{A^{\alpha_1}h},\eta_l^{A^{\alpha_2}g})dW(s)\Big).
			\end{aligned}
		\end{align}
		Note that
		\begin{align*}
			&\ D^2U^\tau(t_{n+1},x)(A^{\alpha_1}h,A^{\alpha_2}g)\\
			& =  \mathbb E[D^2\phi(X_{n+1})(\eta_{n+1}^{A^{\alpha_1}h},\eta_{n+1}^{A^{\alpha_2}g})]+\mathbb E[D\phi(X_{n+1})\zeta_{n+1}^{A^{\alpha_1}h,A^{\alpha_2}g}]=:\mathcal E_{n+1}^1+\mathcal E_{n+1}^2.
		\end{align*}
		
		Set $K_x=1+\|x\|_\gamma^{q(q+1)}$ and $\sigma=\alpha_1+\alpha_2<1$. By $\eta_{n+1}^{A^\lambda v}=S_\tau^{n+1}A^\lambda v+\tilde\eta_{n+1}^{A^\lambda v}$, \eqref{est-stau}, and \eqref{est-tilde-eta-refined}, we have, for $0\le\lambda<1/2$ and $v\in H_N$,
		\begin{align*}
			\|\eta_{n+1}^{A^\lambda v}\|_{L^2(\Omega;H)}
			&\le C(t_{n+1}^{-\lambda}+K_x^\lambda+K_x^{1/2}t_{n+1}^{1/2-\lambda})\|v\|+C\tau^{1/2}\|A^\lambda v\|\\
			&\le C(1+K_x t_{n+1})^{1/2}(t_{n+1}^{-\lambda}+K_x^\lambda)\|v\|+C\tau^{1/2}\|A^\lambda v\|.
		\end{align*} 
		By H\"older and Young inequalities, the boundedness of $D^2\phi$, and \eqref{est-eta-n-L2}, we obtain
		\begin{align*}
			|\mathcal E_{n+1}^1|
			&\le C(1+t_{n+1}^{-\sigma}+\|x\|_\gamma^{2q(q+1)}) \|h\|\|g\| +C\tau\|A^{\alpha_1}h\|\|A^{\alpha_2}g\| \\
			&\quad+C\tau^{1/2}(1+t_{n+1}^{-\sigma}+\|x\|_\gamma^{q(q+1)/2})
			(\|A^{\alpha_1}h\|\|g\|+\|h\|\|A^{\alpha_2}g\|).
		\end{align*} 
		By \eqref{zeta-n-sum}, $\mathcal E_{n+1}^2=\mathcal G_1+\mathcal B$, where $\mathcal G_1$ and $\mathcal B$ are defined in Lemmas \ref{lm-D2Utau-drift} and \ref{lm-D2Utau-diffusion}, respectively. Applying these lemmas, we obtain
		\begin{align*}
			&|D^2U^\tau(t_{n+1},x)(A^{\alpha_1}h,A^{\alpha_2}g)|
			\le|\mathcal E_{n+1}^1|+|\mathcal G_1|+|\mathcal B|\\
			&\le C(1+t_{n+1}^{-\sigma}+\|x\|_\gamma^{q_0})\|h\|\|g\|
			+C\tau(1+\|x\|_\gamma^{q_0})\|A^{\alpha_1}h\|\|A^{\alpha_2}g\| \\
			&\quad+C\tau^{1/2}(1+t_{n+1}^{-\sigma}+\|x\|_\gamma^{q_0})
			(\|A^{\alpha_1}h\|\|g\|+\|h\|\|A^{\alpha_2}g\|).
		\end{align*}
		Thus the proof is completed.
	\end{proof}

	\subsection {Regularity of BKE} 
	
	We are ready to establish regularity estimates for $DU^N(t,\cdot)$ and $D^2U^N(t,\cdot)$ that are uniform with respect to $N$.
	
	\begin{tm}\label{tm-DU}
		Assume (A1)--(A3). For any $\phi \in \mathcal C_b^2(H; \mathbb R)$, $\alpha \in [0,1)$ and $\alpha_1,\alpha_2 \in [0,1/2)$, there exists $C$ such that for all $t \in (0,T]$ and $h,g \in  H_N$,
		\begin{align}
			|DU^N(t,x) (A^\alpha h)|& \le  C(1+t^{-\alpha}+\|x\|_\gamma^{3q^2+2q})\|h\|, \label{DU}  \\
			|D^2U^N(t,x) (A^{\alpha_1}h, A^{\alpha_2} g)|& \le  C(1+t^{-(\alpha_1+\alpha_2)}+\|x\|_\gamma^{q_0})\|h\|\|g\|. \label{D2U} 
		\end{align}
	\end{tm}
	
	\begin{proof}
		For any $t\in(0,T]$ and positive integer $K$ satisfying $K\ge(4K_3^++2)T$, define $\tau_K=t/K$ and $t_m=m\tau_K$ for $m=0,\ldots,K$. 
		According to \cite[Theorem 4.1]{LiuQiao2021}, the discrete auxiliary process converges to the mild solution with strong order $1/2$:
		\begin{align*}
			\max_{0\le n\le K-1}\|X^N(t_{n+1})-X_{n+1}\|_{L^2(\Omega;H)}\le C \tau_K^{1/2}.
		\end{align*}
		Consequently, there exists $C(x)$ independent of $t$ and $\tau_K$ (for all such $K$) such that
		\begin{align}\label{utau-u}
			\begin{aligned}
				|U^{\tau_K}(t_K,x)-U^N(t_K,x)| 
				\le C(x) \tau_K^{1/2}.
			\end{aligned}
		\end{align}
		
	By \eqref{utau-u}, the fundamental theorem of calculus and \eqref{DUtau}, there exists $C$ independent of $t$ and $\tau_K$ such that for any $\varepsilon>0$ and $h \in H_N$,
		\begin{align*}
			|DU^N(t,x) (A^\alpha h)| &= \lim_{\varepsilon\downarrow0}
			\varepsilon^{-1} |U^N(t,x+\varepsilon A^\alpha h)-U^N(t,x)| \\
			& =  \lim_{\varepsilon\downarrow0}\lim_{K\to \infty}
			\varepsilon^{-1}  |U^{\tau_K}(t,x+\varepsilon A^\alpha h)-U^{\tau_K}(t,x)|\\
			& \le  C(1+t^{-\alpha}+\|x\|_\gamma^{3q^2+2q})\|h\|.
		\end{align*} 
		This shows the first estimate \eqref{DU}.
		
		By the second-order differentiability of $U^N(t,\cdot)$, \eqref{utau-u}, the fundamental theorem of calculus, and Proposition \ref{prop-D2Utau}, we obtain
		\begin{align*}
			&\ |D^2U^N(t,x)(A^{\alpha_1}h,A^{\alpha_2}g)|\\
			& =  \lim_{\varepsilon\downarrow0}\varepsilon^{-2}|U^N(t,x+\varepsilon A^{\alpha_1}h+\varepsilon A^{\alpha_2}g)\\
			&\quad\quad\quad\quad\quad-U^N(t,x+\varepsilon A^{\alpha_1}h)-U^N(t,x+\varepsilon A^{\alpha_2}g)+U^N(t,x)|\\
			& =  \lim_{\varepsilon\downarrow0}\lim_{K\to \infty}\varepsilon^{-2}|U^{\tau_K}(t,x+\varepsilon A^{\alpha_1}h+\varepsilon A^{\alpha_2}g)\\
			&\quad\quad\quad\quad\quad-U^{\tau_K}(t,x+\varepsilon A^{\alpha_1}h)-U^{\tau_K}(t,x+\varepsilon A^{\alpha_2}g)+U^{\tau_K}(t,x)|\\
			& \le  C\lim_{\varepsilon\downarrow0} \int_0^1 \int_0^1 (1+t^{-(\alpha_1+\alpha_2)}+\|x+\theta\varepsilon A^{\alpha_1}h+\eta\varepsilon A^{\alpha_2}g\|_\gamma^{q_0} )\,d\eta\,d\theta\,\|h\|\|g\|\\
			& \quad +C\lim_{\varepsilon\downarrow0}\lim_{K\to \infty}\tau_K^{1/2} \int_0^1 \int_0^1 (1+t^{-(\alpha_1+\alpha_2)}+\|x+\theta\varepsilon A^{\alpha_1}h+\eta\varepsilon A^{\alpha_2}g\|_\gamma^{q_0} )\,d\eta\,d\theta\,\\
			&\qquad\qquad\qquad\qquad \qquad \qquad \times(\|A^{\alpha_1}h\|\|g\|+\|h\|\|A^{\alpha_2}g\|)\\
			& \quad +C\lim_{\varepsilon\downarrow0}\lim_{K\to \infty}\tau_K \int_0^1 \int_0^1 (1+\|x+\theta\varepsilon A^{\alpha_1}h+\eta\varepsilon A^{\alpha_2}g\|_\gamma^{q_0} )\,d\eta\,d\theta\,\|A^{\alpha_1}h\|\|A^{\alpha_2}g\|\\
			& =  C(1+t^{-(\alpha_1+\alpha_2)}+\|x\|_\gamma^{q_0})\|h\|\|g\|.
		\end{align*}
		This shows the second estimate \eqref{D2U} and completes the proof.
	\end{proof}

	\section{Weak Error Estimates of Spectral Galerkin Approximation}
	\label{sec5}
	
	In this section, we investigate the sharp weak error estimate of the SGA to Eq.\ \eqref{spde}. Since $\lambda_N\sim N^{2/d}$ as $N\to\infty$, the weak error estimate \eqref{err} implies a spatial weak convergence order of $2\gamma$ with respect to $N^{-1/d}$, which is twice the known sharp strong convergence order $\gamma$.
	
	\begin{tm}\label{tm-err}
		Assume (A1)--(A3), and $A$ and $G(u)$ share the eigenbasis $\{\varphi_j\}$ for all $u\in H$. For any $\phi  \in  \mathcal{C}_b^2(H; \mathbb R)$, there exists $C$ such that
		\begin{align} \label{err}
			|\mathbb{E} \phi(X(T)) -\mathbb{E} \phi(X^{N}(T))| \le C(1+\|x\|_{\gamma}^{(q+1)(q_0+2)})\lambda_N^{-\gamma}.
		\end{align}
	\end{tm}
	
	\begin{proof}
		By the strong convergence of the SGA \cite[Theorem 1.1]{LiuQiao2021} and the boundedness of $D\phi$, we have
		\begin{align} \label{x-xn}
			|\mathbb E\phi(X(T))-\mathbb E\phi(X^N(T))|
			=\lim_{M\to\infty}|\mathbb E\phi(X^M(T))-\mathbb E\phi(X^N(T))|.
		\end{align}
		Fix an integer $M>N$. For every $x \in  H$, $U^M(0,P_Mx)=\phi(P_Mx)$.
		We split the weak error as
		\begin{align}\label{error-split} 
			 |\mathbb{E}[\phi(X^M(T))] - \mathbb{E}[\phi(X^N(T))]| & = |\mathbb{E}[U^M(T,P_Mx)] - \mathbb{E}[U^M(0,X^N(T))]| \nonumber \\
			& \le  |\mathbb{E}[U^M(T,P_Mx)] - \mathbb{E}[U^M(T,P_Nx)]| \notag \\
			& \quad + |\mathbb{E}[U^M(T,P_Nx)] - \mathbb{E}[U^M(0,X^N(T))]|.
		\end{align}
		
		By the fundamental theorem of calculus and Theorem \ref{tm-DU}, we have
		\begin{align} \label{M-N}
			&|\mathbb{E}[U^M(T,P_Mx)] - \mathbb{E}[U^M(T,P_Nx)]| \notag \\
			& =  \Big|\mathbb{E} \int_0^1 DU^M(T,\theta P_Mx+(1-\theta)P_Nx) ((P_M-P_N)x) d\theta \Big| \notag \\ 
			& \le  C(1 + \|x\|_{\gamma}^{3q^2+2q+1}) \lambda_N^{-\gamma}.
		\end{align}
		
		Now we estimate the second term in \eqref{error-split}.
		Applying It\^o formula yields
		\begin{align*} 
				&\ U^M(0,X^{N}(T)) - U^M(T,X^{N}(0))\\
				& =   \int_0^T -\partial_t U^M(T-t,X^N) + (DU^M(T-t,X^N)[-AX^N+P_NF(X^N)] dt\\
				&+  \int_0^T DU^M(T-t, X^N)[P_NG(X^N)dW(t)] \\
				&+ \frac{1}{2} \int_0^T\mathrm{Tr} \{D^2U^M(T-t,X^N)(P_NG(X^N)Q^{\frac{1}{2}})(P_NG(X^N)Q^{\frac{1}{2}})^* \}dt.
		\end{align*}
		Hereafter, we omit the integration variable \(t\) in \(X^N\).
		Then, we have
		\begin{align*}
			& |\mathbb{E}[U^M(T,P_Nx)] - \mathbb{E}[U^M(0,X^N(T))]|\\ 
			& \le  \Big|\mathbb{E} \int_{0}^{T} DU^M(T-t, X^N) [(P_M-P_N)F(X^N)] dt\Big|\\
			&+ \frac{1}{2}\Big| \mathbb{E} \int_0^T \mathrm{Tr} \{D^2U^M(T-t,X^N)(P_NG(X^N)Q^{\frac{1}{2}})(P_NG(X^N)Q^{\frac{1}{2}})^*\\
			&\quad\quad\quad-D^2U^M(T-t,X^N)(P_MG(X^N)Q^{\frac{1}{2}})(P_MG(X^N)Q^{\frac{1}{2}})^* \} dt\Big|\\
			&=: e^1 + e^2.
		\end{align*}
		By Theorem \ref{tm-DU} and the estimates \eqref{est-F-gamma} and \eqref{est-XN}, we have
		\begin{align*}
			e^1
			& \le C \lambda_N^{-\gamma} \mathbb{E} \int_{0}^{T} (1+(T-t)^{-\frac{\gamma}{2}}+\|X^N\|_{\gamma}^{3q^2+2q}) 
			\|F(X^N)\|_\gamma dt\\
			& \le  C(1+\|x\|_{\gamma}^{(q+1)(3q^2+3q+1)}) \lambda_N^{-\gamma}.
		\end{align*}
		Notice that
		\begin{align*}
			&\ (P_NG(X^N)Q^{\frac{1}{2}})(P_NG(X^N)Q^{\frac{1}{2}})^* - (P_MG(X^N)Q^{\frac{1}{2}})(P_MG(X^N)Q^{\frac{1}{2}})^*\\
			& =  P_NG(X^N)QG^*(X^N)(P_N-P_M) + (P_N-P_M)G(X^N)QG^*(X^N)P_M.
		\end{align*}
		Then we get
		\begin{align*}
			e^2 
			& \le  \frac{1}{2} \mathbb{E} \int_0^T\Big| \mathrm{Tr} \{D^2U^M(T-t,X^N)(P_N-P_M)G(X^N)QG^*(X^N)P_M \}\Big| dt\\
			& \quad + \frac{1}{2} \mathbb{E} \int_0^T\Big| \mathrm{Tr} \{D^2U^M(T-t,X^N)P_NG(X^N)QG^*(X^N)(P_N-P_M) \}\Big| dt\\
			&=: e^{2,1}+e^{2,2}.
		\end{align*}
		By (A2), $G(X^N)Q^{1/2}\varphi_j\in\operatorname{span}\{\varphi_j\}$. 
		Hence for $N<j\le M$,
			\begin{align*} 
			P_MG(X^N)Q^{1/2}\varphi_j
			=-(P_N-P_M)G(X^N)Q^{1/2}\varphi_j,
			& \quad N<j\le M,\\
			(P_N - P_M)G(X^N)Q^{1/2}\varphi_j = 0,
			& \quad j \le N \text{ or } j > M.
			\end{align*}  
Thus, by \eqref{D2U}, (A2), and \eqref{est-XN}, we obtain
			\begin{align*}
				e^{2,1}
				&=\frac12\mathbb E\int_0^T\Big| \sum_{j=1}^{\infty}D^2U^M(T-t,X^N) ([P_N-P_M] G(X^N)Q^{1/2}\varphi_j,\\
				&\qquad\qquad\qquad [P_N-P_M] G(X^N)Q^{1/2}\varphi_j) \Big|\,dt\\
				&\le C\mathbb E\int_0^T\bigl(1+(T-t)^{-\gamma/2}+\|X^N\|_\gamma^{q_0}\bigr)
				\|A^{-\gamma/4}(P_N-P_M)G(X^N)\|_{\mathcal L_2^0}^2\,dt\\
				&\le C \lambda_N^{-\gamma} \mathbb E\int_0^T\bigl(1+(T-t)^{-\gamma/2}+\|X^N\|_\gamma^{q_0}\bigr)
				\|G(X^N)\|_{\mathcal L_2^{\gamma/2}}^2\,dt\\
				&\le C(1+\|x\|_\gamma^{(q+1)(q_0+2)}) \lambda_N^{-\gamma}.
		\end{align*}
		Similarly, we get
		\begin{align*}
			e^{2,2} \le C(1+\|x\|_{\gamma}^{(q+1)(q_0+2)})  \lambda_N^{-\gamma}.
		\end{align*}
		To sum up the above two estimates, we deduce that
		\begin{align} \label{PN-XN}
|\mathbb{E}[U^M(T,P_Nx)] - \mathbb{E}[U^M(0,X^N(T))]| \le C(1+\|x\|_{\gamma}^{(q+1)(q_0+2)}) \lambda_N^{-\gamma}.
		\end{align}
		Combining the estimates \eqref{x-xn}--\eqref{PN-XN}, and letting $M\to\infty$, we obtain \eqref{err}.  
	\end{proof}
	
	\begin{rk} 
		A class of diffusion coefficients satisfying (A2) such that $A$ and $G(u)$ share the eigenbasis $\{\varphi_j\}$ is given by
		\begin{equation*}
			G(u) \varphi_j= g_j((u,\varphi_j)) \varphi_j,\quad u \in H, \quad j \in \mathbb N_+,
		\end{equation*}
		where $g_j\in\mathcal C^2_b(\mathbb R; \mathbb R)$ with $g_j(0)=0$. Then it is not difficult to show that $G\in\mathcal C_b^2(H;\mathcal L_2^0)$ and
		$\|G(u)\|_{\mathcal L_2^1}^2 
		\le C \|u\|_1^2$ for all $u\in\dot H^1$.
	\end{rk}

	\section{Numerical experiments}
	\label{sec-numerics}
	
	Let $\mathcal O=(0,1)^2$ and denote by $e_{i,j}(x,y)=2\sin(i\pi x)\sin(j\pi y)$ and $\lambda_{i,j}=\pi^2(i^2+j^2)$ for $i,j \ge 1$ the eigenfunctions and eigenvalues of operator $A$. Reordering the eigenvalues $\lambda_{i,j}$ in nondecreasing order and denoting the corresponding eigenpairs by $\{(\lambda_j,e_j)\}_{j\ge1}$, we have $\lambda_j\sim j$. Let $\{q_m=m^{-2.0001}\}$ be eigenvalues of the covariance operator $Q$.
	
	Consider the two-dimensional stochastic reaction--diffusion equation
	\begin{equation*}
		dX(t)+AX(t)\,dt=f(X(t))\,dt+\tfrac12(X(t),e_1)\,dW(t),\qquad t\in(0,0.1],
	\end{equation*}
	with $X(0)=x$. We consider the following three drift functions:
	\begin{itemize}
		\item[(i)] the SACE: $f(\xi)=\xi-\xi^3$;
		\item[(ii)] the stochastic Nagumo equation: $f(\xi)=\xi(1-\xi)(\xi-1/2)$;
		\item[(iii)] the stochastic cubic--quintic Ginzburg--Landau equation: $f(\xi)=\xi+\xi^3-\xi^5$.
	\end{itemize}
	The test function is chosen as $\phi(u)=\exp(-\|u\|^2)$.
	
	In forthcoming computations, we fix a time step-size $\tau=1/1000$ and apply a drift-implicit Euler scheme to set up a fully discrete scheme.
	We compute $M=1000$ independent sample trajectories in each Galerkin subspace $H_{N^2}=\mathrm{Span}\{e_{i,j}:1\le i,j\le N\}$ with $N=6,8,10,12$, respectively, and regard the numerical solution in $H_{32^2}$ as the reference solution to detect the spatial weak errors and convergence orders
	
	\paragraph{Case 1: $\gamma=1.5$.}
	We choose $x=\sum_{j=1}^{\infty}\frac{\log2}{2\sqrt j\,\log(j+1)}(\frac{\lambda_1}{\lambda_j})^{3/4}e_j$.
	Note that $\|x\|_{3/2}^2<\infty$ whereas $\|x\|_{3/2+\varepsilon}=\infty$ for every $\varepsilon>0$. Thus $x\in\dot H^{1.5}$ and $x\notin\dot H^{1.5+\varepsilon}$ for any $\varepsilon>0$. Weak errors and convergence orders are reported in Table~\ref{table-spatial-weak-errors-gamma15}.
	
	\begin{table}[H]
		\centering
		\small
		\setlength{\tabcolsep}{4pt}
		\caption{Spatial weak errors and convergence orders for $\gamma=1.5$.}
		\label{table-spatial-weak-errors-gamma15}
		\begin{tabular}{c|cc|cc|cc}
			\toprule
			& \multicolumn{2}{c|}{Allen--Cahn} & \multicolumn{2}{c|}{Nagumo} & \multicolumn{2}{c}{Ginzburg--Landau}\\
			$N$ & weak error & order & weak error & order & weak error & order\\
			\midrule
			$6$ & $2.616\times10^{-7}$ & $--$ & $2.237\times10^{-7}$ & $--$ & $2.801\times10^{-7}$ & $--$\\
			$8$ & $1.164\times10^{-7}$ & $2.815$ & $1.004\times10^{-7}$ & $2.786$ & $1.269\times10^{-7}$ & $2.751$\\
			$10$ & $6.187\times10^{-8}$ & $2.832$ & $5.345\times10^{-8}$ & $2.824$ & $6.765\times10^{-8}$ & $2.820$\\
			$12$ & $3.612\times10^{-8}$ & $2.953$ & $3.121\times10^{-8}$ & $2.951$ & $3.949\times10^{-8}$ & $2.952$\\
			\bottomrule
		\end{tabular}
	\end{table}
	
	\paragraph{Case 2: $\gamma$ close to $2$.}
	We choose $x=\sum_{j=1}^{\infty}\frac1{2\sqrt j}\frac{\lambda_1}{\lambda_j}e_j$.
	Note that $\|x\|_{2-\varepsilon}^2<\infty$ whereas $\|x\|_{2}=\infty$ for every $\varepsilon>0$.
	Hence $x\in\dot H^\gamma$ for every $\gamma\in(1,2)$ and $x\notin\dot H^2$. Weak errors and convergence orders are reported in Table~\ref{table-spatial-weak-errors-gamma2}.
	
	\begin{table}[H]
		\centering
		\small
		\setlength{\tabcolsep}{4pt}
		\caption{Spatial weak errors and convergence orders for $\gamma=2-$.}
		\label{table-spatial-weak-errors-gamma2}
		\begin{tabular}{c|cc|cc|cc}
			\toprule
			& \multicolumn{2}{c|}{Allen--Cahn} & \multicolumn{2}{c|}{Nagumo} & \multicolumn{2}{c}{Ginzburg--Landau}\\
			$N$ & weak error & order & weak error & order & weak error & order\\
			\midrule
			$6$ & $3.613\times10^{-7}$ & $--$ & $3.046\times10^{-7}$ & $--$ & $3.748\times10^{-7}$ & $--$\\
			$8$ & $1.239\times10^{-7}$ & $3.722$ & $1.064\times10^{-7}$ & $3.657$ & $1.330\times10^{-7}$ & $3.602$\\
			$10$ & $5.507\times10^{-8}$ & $3.632$ & $4.753\times10^{-8}$ & $3.609$ & $5.992\times10^{-8}$ & $3.573$\\
			$12$ & $2.730\times10^{-8}$ & $3.850$ & $2.362\times10^{-8}$ & $3.837$ & $2.982\times10^{-8}$ & $3.828$\\
			\bottomrule
		\end{tabular}
	\end{table}

	\section*{Acknowledgements}
	The authors are supported by the National Natural Science Foundation of China (12571428, 12671474), Guangdong Basic and Applied Basic Research Foundation, 2024A1515012348, Shenzhen Basic Research Special Project (Natural Science Foundation) Basic Research (General Project), JCYJ20240813094919026, and the Project for Enhancing the Research and Innovation Capacity of the Education Department of Jilin Province (2025KC028).
	
	\bibliographystyle{plain}
	\bibliography{references.bib}

@article {AnderssonLarsson2016,
	AUTHOR = {Andersson, A. and Larsson, S.},
	TITLE = {Weak convergence for a spatial approximation of the nonlinear
	stochastic heat equation},
	JOURNAL = {Math. Comp.},
	FJOURNAL = {Mathematics of Computation},
	VOLUME = {85},
	YEAR = {2016},
	NUMBER = {299},
	PAGES = {1335--1358},
	ISSN = {0025-5718,1088-6842},
	MRCLASS = {65M60 (35R60 60H07 60H15 60H35 65M75)},
	MRNUMBER = {3454367},
	MRREVIEWER = {Akhtar\ A.\ Khan},
	DOI = {10.1090/mcom/3016},
	URL = {https://doi.org/10.1090/mcom/3016},
}

@article {BrehierDebussche2018,
	AUTHOR = {Br\'{e}hier, C.-E. and Debussche, A.},
	TITLE = {Kolmogorov equations and weak order analysis for {SPDE}s with
	nonlinear diffusion coefficient},
	JOURNAL = {J. Math. Pures Appl. (9)},
	FJOURNAL = {Journal de Math\'{e}matiques Pures et Appliqu\'{e}es.
	Neuvi\`eme S\'{e}rie},
	VOLUME = {119},
	YEAR = {2018},
	PAGES = {193--254},
	ISSN = {0021-7824,1776-3371},
	MRCLASS = {60H15 (35R15 35R60 60H07 60H35)},
	MRNUMBER = {3862147},
	MRREVIEWER = {Jorge\ A.\ Le\'{o}n},
	DOI = {10.1016/j.matpur.2018.08.010},
	URL = {https://doi.org/10.1016/j.matpur.2018.08.010},
}

@misc{CaiLiuWu2026,
	title={Uniform-in-Time Weak and Ergodic Error Estimates of a Nonlinearity-Explicit Full Discretization for Superlinear {SPDE}s Driven by Multiplicative Noise},
	author={Cai, J. and Liu, Z. and Wu, X.},
	year={2026},
	note = {arXiv:2607.19250}
}

@article {CuiHongSun2021,
	AUTHOR = {Cui, J. and Hong, J. and Sun, L.},
	TITLE = {Weak convergence and invariant measure of a full
	discretization for parabolic {SPDE}s with non-globally
	{L}ipschitz coefficients},
	JOURNAL = {Stochastic Process. Appl.},
	FJOURNAL = {Stochastic Processes and their Applications},
	VOLUME = {134},
	YEAR = {2021},
	PAGES = {55--93},
	ISSN = {0304-4149,1879-209X},
	MRCLASS = {60H15 (37L40 60H35)},
	MRNUMBER = {4200853},
	MRREVIEWER = {David\ Cohen},
	DOI = {10.1016/j.spa.2020.12.003},
	URL = {https://doi.org/10.1016/j.spa.2020.12.003},
}

@book {DaPratoZabczyk2014,
	AUTHOR = {Da Prato, G. and Zabczyk, J.},
	TITLE = {Stochastic equations in infinite dimensions},
	SERIES = {Encyclopedia of Mathematics and its Applications},
	VOLUME = {152},
	EDITION = {Second},
	PUBLISHER = {Cambridge University Press, Cambridge},
	YEAR = {2014},
	PAGES = {xviii+493},
	ISBN = {978-1-107-05584-1},
	MRCLASS = {60H15 (34F05 34Gxx)},
	MRNUMBER = {3236753},
	MRREVIEWER = {David\ Nualart},
	DOI = {10.1017/CBO9781107295513},
	URL = {https://doi.org/10.1017/CBO9781107295513},
}

@article{GarciaOjalvoParrondoSanchoVandenBroeck1996,
	author  = {Garc{\'i}a-Ojalvo, J. and Parrondo, J. M. R. and Sancho, J. M. and Van den Broeck, C.},
	title   = {Reentrant transition induced by multiplicative noise
	in the time-dependent {Ginzburg--Landau} model},
	journal = {Phys. Rev. E},
	FJOURNAL = {Physical Review E},
	volume  = {54},
	pages   = {6918--6921},
	year    = {1996},
	doi     = {10.1103/PhysRevE.54.6918}
}

@article{GarciaOjalvoSaguesSanchoSchimanskyGeier2002,
	author  = {Garc{\'i}a-Ojalvo, J. and Sagu{\'e}s, F. and Sancho, J. M. and Schimansky-Geier, L.},
	title   = {Noise-enhanced excitability in bistable activator-inhibitor media},
	journal = {Phys. Rev. E},
	FJOURNAL = {Physical Review E},
	volume  = {65},
	number  = {1},
	pages   = {011105},
	year    = {2002},
	doi     = {10.1103/PhysRevE.65.011105}
}

@article{GrafakosOh2014,
	author  = {Grafakos, L. and Oh, S.},
	title   = {The {Kato--Ponce} inequality},
	journal = {Comm. Partial Differential Equations},
	FJOURNAL = {Communications in Partial Differential Equations},
	volume  = {39},
	number  = {6},
	pages   = {1128--1157},
	year    = {2014},
	doi     = {10.1080/03605302.2013.822885}
}

@article{HohenbergHalperin1977,
	author  = {Hohenberg, P. C. and Halperin, B. I.},
	title   = {Theory of dynamic critical phenomena},
	journal = {Rev. Modern Phys.},
	FJOURNAL = {Reviews of Modern Physics},
	volume  = {49},
	number  = {3},
	pages   = {435--479},
	year    = {1977},
	doi     = {10.1103/RevModPhys.49.435}
}

@article {Liu2026,
	AUTHOR = {Liu, Z.},
	TITLE = {Numerical ergodicity and uniform estimate of monotone {SPDE}s
	driven by multiplicative noise},
	JOURNAL = {J. Comput. Math.},
	FJOURNAL = {Journal of Computational Mathematics},
	VOLUME = {44},
	YEAR = {2026},
	NUMBER = {1},
	PAGES = {84--102},
	ISSN = {0254-9409,1991-7139},
	MRCLASS = {65C30 (60H15 60H35)},
	MRNUMBER = {4992679},
	DOI = {10.4208/jcm.2409-m2024-0041},
	URL = {https://doi.org/10.4208/jcm.2409-m2024-0041},
}

@article {LiuQiao2021,
	AUTHOR = {Liu, Z. and Qiao, Z.},
	TITLE = {Strong approximation of monotone stochastic partial
	differential equations driven by multiplicative noise},
	JOURNAL = {Stoch. Partial Differ. Equ. Anal. Comput.},
	FJOURNAL = {Stochastics and Partial Differential Equations. Analysis and Computations},
	VOLUME = {9},
	YEAR = {2021},
	NUMBER = {3},
	PAGES = {559--602},
	ISSN = {2194-0401,2194-041X},
	MRCLASS = {65M60 (35R60 60H15 60H35)},
	MRNUMBER = {4297233},
	DOI = {10.1007/s40072-020-00179-2},
	URL = {https://doi.org/10.1007/s40072-020-00179-2},
}

@article {QiWang2019,
	AUTHOR = {Qi, R. and Wang, X.},
	TITLE = {Optimal error estimates of {G}alerkin finite element methods
	for stochastic {A}llen-{C}ahn equation with additive noise},
	JOURNAL = {J. Sci. Comput.},
	FJOURNAL = {Journal of Scientific Computing},
	VOLUME = {80},
	YEAR = {2019},
	NUMBER = {2},
	PAGES = {1171--1194},
	ISSN = {0885-7474,1573-7691},
	MRCLASS = {60H35 (60H15 65M60 65M75)},
	MRNUMBER = {3977202},
	DOI = {10.1007/s10915-019-00973-8},
	URL = {https://doi.org/10.1007/s10915-019-00973-8},
}

@book {Thomee2006,
	AUTHOR = {Thom\'ee, V.},
	TITLE = {Galerkin finite element methods for parabolic problems},
	SERIES = {Springer Series in Computational Mathematics},
	VOLUME = {25},
	EDITION = {Second},
	PUBLISHER = {Springer-Verlag, Berlin},
	YEAR = {2006},
	PAGES = {xii+370},
	ISBN = {978-3-540-33121-6; 3-540-33121-2},
	MRCLASS = {65-02 (65M15 65M60)},
	MRNUMBER = {2249024},
}

@article{vanSaarloosHohenberg1992,
	author  = {van Saarloos, W. and Hohenberg, P. C.},
	title   = {Fronts, pulses, sources and sinks in generalized complex {Ginzburg--Landau} equations},
	journal = {Phys. D},
	FJOURNAL = {Physica D. Nonlinear Phenomena},
	volume  = {56},
	number  = {4},
	pages   = {303--367},
	year    = {1992},
	doi     = {10.1016/0167-2789(92)90175-M}
}

@article {WangCao2026,
	AUTHOR = {Wang, Y. and Cao, W.},
	TITLE = {Approximation of the invariant measure for the stochastic
	{A}llen-{C}ahn equation via an explicit fully discrete scheme},
	JOURNAL = {BIT},
	FJOURNAL = {BIT. Numerical Mathematics},
	VOLUME = {66},
	YEAR = {2026},
	NUMBER = {2},
	PAGES = {Paper No. 29, 32},
	ISSN = {0006-3835,1572-9125},
	MRCLASS = {65C30 (60H15 60H35)},
	MRNUMBER = {5061998},
	DOI = {10.1007/s10543-026-01127-7},
	URL = {https://doi.org/10.1007/s10543-026-01127-7},
}

@misc{ZhangZouCao2026,
	author        = {Zhang, M. and Zou, Y. and Cao, Y.},
	title         = {Optimal Order Weak Error Estimates of a Full Discretization
	to Stochastic {Allen--Cahn} Equation with {Nemytskii} Type Diffusions},
	year          = {2026},
	doi           = {10.48550/arXiv.2611.37354},
	url           = {https://arxiv.org/abs/2611.37354},
	note = {arXiv:2611.37354}
}

@article{ZhangZouCao2027,
	author  = {Zhang, M. and Zou, Y. and Cao, Y.},
	title   = {Optimal weak convergence and invariant measure of a full discretization to stochastic {Allen--Cahn} equation driven by additive noise},
	journal = {J. Comput. Appl. Math.},
	FJOURNAL = {Journal of Computational and Applied Mathematics},
	volume  = {491},
	pages   = {118049},
	year    = {2027},
	doi     = {10.1016/j.cam.2026.118049}
}

@article {ZhangZouZhangCao2026,
	AUTHOR = {Zhang, M. and Zou, Y. and Zhang, R. and Cao, Y.},
	TITLE = {Weak {C}onvergence of {D}rift-{I}mplicit {E}uler and
	{S}pectral {G}alerkin {A}pproximation to {S}tochastic
	{A}llen--{C}ahn {E}quation {D}riven by {M}ultiplicative
	{T}race-{C}lass {N}oise},
	JOURNAL = {J. Sci. Comput.},
	FJOURNAL = {Journal of Scientific Computing},
	VOLUME = {107},
	YEAR = {2026},
	NUMBER = {1},
	PAGES = {Paper No. 33},
	ISSN = {0885-7474,1573-7691},
	MRCLASS = {60H15 (60H35 65C30)},
	MRNUMBER = {5047196},
	DOI = {10.1007/s10915-026-03240-9},
	URL = {https://doi.org/10.1007/s10915-026-03240-9},
}

@article {Debussche2011,
	AUTHOR = {Debussche, Arnaud},
	TITLE = {Weak approximation of stochastic partial differential
	equations: the nonlinear case},
	JOURNAL = {Math. Comp.},
	FJOURNAL = {Mathematics of Computation},
	VOLUME = {80},
	YEAR = {2011},
	NUMBER = {273},
	PAGES = {89--117},
	ISSN = {0025-5718,1088-6842},
	MRCLASS = {65C30 (60H15 60H35 65M15)},
	MRNUMBER = {2728973},
	MRREVIEWER = {Peter\ E.\ Kloeden},
	DOI = {10.1090/S0025-5718-2010-02395-6},
	URL = {https://doi.org/10.1090/S0025-5718-2010-02395-6},
}
	
\end{document}